\documentclass[12pt,a4paper]{article}

\usepackage[english]{babel}
\usepackage[T1]{fontenc}

\usepackage{lmodern}

\usepackage[top=3.00cm, bottom=3.00cm, left=3.00cm, right=3.00cm]{geometry}

\usepackage{tikz}
\usetikzlibrary{patterns}
\usepackage{pgfplots}
\pgfplotsset{compat=1.12}

\usepackage[numbers]{natbib}

\usepackage{amsmath,amssymb,amsfonts,amscd}
\usepackage{amsthm}

\usepackage{enumitem}
\usepackage{comment}

\usepackage{algorithm}
\usepackage{algpseudocode}

\usepackage[numbered,framed]{matlab-prettifier}
\usepackage[linguistics]{forest}
\forestset{
nice empty nodes/.style={
    for tree={l sep*=2},
    delay={where content={}{shape=coordinate}{}}
},
}

\usepackage{changepage}
\usepackage{xifthen}

\usepackage[colorlinks,citecolor=blue]{hyperref}

\numberwithin{equation}{section}
\setlist[itemize,1]{label=$\bullet$}
\setlist[itemize,2]{label=$\triangleleft$}
\setlist[enumerate,1]{label=(\roman*)}
\setlist[enumerate,2]{label=(\arabic*)}

\usepackage[dvipsnames]{xcolor}
\newcommand{\kblue}{\textcolor[RGB]{0,51,88}}

\newcommand{\korange}{\textcolor[RGB]{255,121,0}}
\newcommand{\kgrey}{\textcolor[RGB]{165, 165, 165}}
\newcommand{\kpink}{\textcolor[RGB]{120,120,120}}

\definecolor{TUIl-orange}{RGB}{255, 121, 0}
\definecolor{TUIl-textblue}{RGB}{0, 51, 88}
\definecolor{TUIl-green}{RGB}{0, 200, 0}
\definecolor{TUIl-grey}{RGB}{165, 165, 165}

\hypersetup{
    breaklinks=true,
    unicode=true,
    pdfpagelayout=OneColumn,
    bookmarksnumbered=true,
    bookmarksopen=true,
    bookmarksopenlevel=0,
    pdfborder={0 0 0},  
    colorlinks=true,
    linkcolor=Cerulean,    
    citecolor=Cerulean,
}

\newtheoremstyle{dotless}{}{}{\itshape}{}{\bfseries}{}{ }{}
\newtheoremstyle{no-italic}{}{}{}{}{\bfseries}{}{ }{}
\theoremstyle{dotless}
\theoremstyle{no-italic}

\newtheorem{theorem}{Theorem}[section]
\newtheorem{lemma}[theorem]{Lemma}
\newtheorem{corollary}[theorem]{Corollary}
\newtheorem{proposition}[theorem]{Proposition}
\newtheorem{definition}[theorem]{Definition}
\newtheorem{remark}[theorem]{Remark}
\newtheorem{example}[theorem]{Example}
\newtheorem{assumption}[theorem]{Assumption}

\newenvironment{msc}%
{\par\noindent{\textbf{MSC 2020:}}\ }{\par}
\newcommand{\mscLink}[1]{\href{https://mathscinet.ams.org/mathscinet/msc/msc2020.html?t=#1}{#1}}

\newenvironment{keywords}%
{\par\noindent{\textbf{Keywords:}}\ }{\par}

\newcommand\email[1]{\href{mailto:#1}{\texttt{#1}}}

\newcommand{\orcid}[1]{ORCID: \href{https://orcid.org/#1}{#1}}

\newcommand*{\R}{\mathbb{R}}
\newcommand*{\N}{\mathbb{N}}
\newcommand*{\B}{\mathbb{B}} 

\DeclareMathOperator{\cl}{cl}			
\DeclareMathOperator{\inner}{int}		
\DeclareMathOperator{\bd}{bd}		    

\newcommand{\set}[2]{\left\lbrace #1 \;\middle|\; #2 \right\rbrace} 
\newcommand{\mins}[1]{\operatorname{min}( #1 )} 
\newcommand{\wmins}[1]{\operatorname{wmin}( #1 )}		      
\newcommand{\maxs}[1]{\operatorname{max}( #1 )}
\newcommand{\Zb}{Z}   

\begin{document}

\title{Existence and uniqueness of local bound sets in multiobjective optimization}
\author{%
	Gabriele Eichfelder%
	\footnote{%
		Technische Universität Ilmenau,
		Institute of Mathematics,
        P.O. Box 10 05 65,
		98684 Ilmenau, 
		Germany, \email{gabriele.eichfelder@tu-ilmenau.de},
		\orcid{0000-0002-1938-6316}
		}%
	\and
    \addtocounter{footnote}{5}
	Daniel Hoff%
	\footnote{%
		Technische Universität Ilmenau,
		Institute of Mathematics, 
        P.O. Box 10 05 65,
		98684 Ilmenau, 
		Germany, \email{daniel.hoff@tu-ilmenau.de},
		\orcid{0009-0001-2725-2692}
		}%
  }

\maketitle


\begin{abstract}
Local lower and upper bound sets are widely used bounding concepts in multiobjective optimization algorithms to approximate optimal sets in the image space. 
We discuss the existence, uniqueness, closedness, and approximation results of these concepts under weak assumptions that allow for a more versatile application.
In particular, we present a theory for applying enclosures to pre-calculated initial enclosures for use in warm-start techniques. Additionally, we present tools for iteratively computing local lower and upper bound sets, as well as the properties of these sets necessary for convergence proofs in approximation methods. Overall, we provide a toolbox of theoretical results for local lower and upper bound sets that simplifies the development of image-space-based approximation algorithms in multiobjective optimization.  
\end{abstract}

\begin{keywords}	
Nonlinear Multiobjective Optimization, Local Upper Bound Set, Local Lower Bound Set, Enclosure, Global Optimization
\end{keywords}

\begin{msc}	
 \mscLink{90C26}, 
 \mscLink{90C29}, 
 \mscLink{90C59}  
\end{msc}


\section{Introduction}

Enclosure algorithms compute an approximation of the nondominated set in multiobjective optimization in the image space by a union of closed boxes, see, for example, \cite{EggenLinkVolkwein2025,EichfelderWarnow2023,EichfelderWarnow2024,EichfelderKirstMengStein2021,LinkVolkwein2023,OhseKampeSchneider2025,UlusoyStoianov2024}.
The lower and upper bounds of the enclosure defining boxes are combined to form the lower and upper bound sets of the enclosure. A detailed motivation for enclosures and further theoretical properties of these sets can be found in \cite{EichfelderHoff2026a}. 


Local lower and upper bound sets are widely used bounding concepts for enclosure algorithms, see, for example, \cite{EggenLinkVolkwein2025,EichfelderWarnow2023,EichfelderWarnow2024,EichfelderKirstMengStein2021,ForgetGodegaardKlamrothNielsenPrzybylski2022,LinkVolkwein2023,OhseKampeSchneider2025,UlusoyStoianov2024,WuYang2025}. 
The search zones induced by these bounds represent the respective search region in which one aims to find further nondominated points to improve the approximation.
Thereby, search zones are given by a point set and an initial set. 
Local lower and upper bound sets are related to the calculation of the search region, as, for example, in \cite{DaechertKlamrothLacourVanderpooten2017, HoaiThiNam2021}, and are used to determine hypervolumes, see \cite{PaqueteSchulzeStiglmayrLourenco2022, YangEmmerichDeutzBaeck2019}. An introduction to the concept of local lower and upper bound sets for finite and stable point sets and for the initial sets being boxes as introduced in  \cite{EichfelderWarnow2022,KlamrothLacourVanderpooten2015} can be found in \cite{EichfelderHoff2026c}. 

In this paper, we study local lower and upper bound sets w.r.t.\ arbitrary point sets and arbitrary initial sets. These concepts have been developed in \cite{EichfelderWarnow2023} for finite and stable point sets and for initial sets being enclosures to apply a warm-start strategy of the respective enclosure method. 
By ``arbitrary'', we mean that we relax the assumptions made in the literature regarding the finiteness, stability, and position of the point sets, as well as the requirement that the initial set be a box. 
Thus advantages of our generalization  are that the point sets need not be stable, as discussed in \cite{Warnow2023}, and need not be contained in the interior of the initial set, as required in \cite{KlamrothLacourVanderpooten2015}. In fact, maintaining the stability of the point sets may require additional computational effort, as illustrated in \cite{LinkVolkwein2023}. Moreover, allowing for points outside the interior of the initial set provides additional flexibility in the development of enclosure methods, see \cite{EichfelderHoff2026c,EichfelderWarnow2023,Warnow2023}. 


As numerical algorithms often include looping through the local lower and upper bound sets, their finiteness is important. Similarly, to have uniquely defined algorithms, their uniqueness is of interest.
The existence is shown in \cite{EichfelderUlus2026} and \cite{EichfelderHoff2026c} w.r.t.\ an initial set being a box and a closed, pointed, solid ordering cone and the non-negative orthant, respectively. The finiteness and uniqueness of local lower and upper bound sets w.r.t.\ an initial set being a box were stated, for example, in \cite{EichfelderUlus2026,EichfelderKirstMengStein2021}. Already, in \cite{KlamrothLacourVanderpooten2015} the authors prove the existence and show the uniqueness of local upper bound sets, but only of those that are iteratively derived by the respective algorithmic approaches. The finiteness of iteratively computed local lower and upper bound sets w.r.t.\ an initial set being an enclosure has been shown in \cite{EichfelderWarnow2023}.
According to \cite{EichfelderHoff2026c}, the finiteness of local lower and upper bound sets w.r.t.\ an initial set being a box or an enclosure has been used implicitly in many theoretical results such as characterizations and approximation results, for example, in \cite{EichfelderWarnow2022,EichfelderWarnow2023,KlamrothLacourVanderpooten2015}.
We will discuss under which conditions local lower and upper bound sets w.r.t.\ arbitrary initial sets exist and that they are, in general, neither finite nor unique. However, for initial sets being enclosures they are finite and unique under appropriate assumptions.  


In 
\cite{EichfelderWarnow2022,EichfelderWarnow2023,EichfelderWarnow2024,EichfelderKirstMengStein2021}, local lower and upper bound sets are used in enclosure methods to approximate the nondominated set of continuous nonlinear multiobjective and multiobjective (mixed-)integer optimization problems. Recent applications of box-coverage methods to the approximation of high-dimensional performance spaces of analog integrated circuits can be found in \cite{OhseSchneider2025,OhseKampeSchneider2025}.
In \cite{EichfelderStein2024} it is shown that the approximation method from \cite{EichfelderKirstMengStein2021} determines an enclosure given by local upper bound sets
w.r.t.\ initial sets being a box that not only covers the nondominated set but also the  boundary of the upper image set intersected with the initial box. 
We slightly extend these results to approximate not only these sets but also the weakly nondominated set by enclosures given by local upper bound sets w.r.t.\ initial sets being already an enclosure and given by a lower bound set of the nondominated set. 


Furthermore, we investigate properties of local lower and upper bound sets that are computed iteratively by the method in \cite{EichfelderWarnow2023,Warnow2023} for a finite point set and an initial set being an enclosure. These properties are required in convergence examinations of enclosure methods to apply, for example, the estimation rules from \cite{EichfelderHoff2026a}
for the width of an enclosure as a quality measure. Very recently, Warnow \cite{Warnow2026} has presented a common framework for quality measures of different types of approximations of the nondominated set, including enclosures given by local lower and upper bound sets.


In summary, this paper establishes a foundation of theoretical results for further developing image-space-based approximation algorithms in multiobjective optimization using local lower or upper bound sets.


The remainder of the paper is organized as follows. First, in Section \ref{sec:preliminaries}, we introduce the required notation, present basic concepts in multiobjective optimization, and recall some basic concepts of enclosures.  
Next, in Section \ref{sec:generalized_local_bound_sets}, we are concerned with local lower and upper bound sets and their properties. In Section \ref{sec:basic_notion_generalized_local_bound_sets},  we introduce local lower and upper bound sets and discuss closedness, finiteness, and uniqueness of these sets. 
In Section \ref{sec:characterization_existence_uniqueness_generalized_local_upper_bound_sets}, we provide the announced existence and uniqueness results in the general setting. 
In Section \ref{sec:characterization_existence_uniqueness_generalized_local_upper_bound_sets_enclosures}, we derive finiteness and uniqueness results for local lower and upper bound sets given by finite point sets and initial sets being enclosures.
In Section \ref{sec:approximation_generalized_local_upper_bound_set}, we discuss approximations of optimal sets by local lower and upper bound sets.
In Section \ref{sec:specific_generalized_local_upper_bound_sets}, we present algorithms to iteratively compute local lower and upper bound sets, and investigate further properties for convergence proofs in approximation methods. Finally, we close the paper in Section \ref{sec:conclusions} with a brief summary and an outlook on further research.

\section{Preliminaries} \label{sec:preliminaries}

In this section, we introduce the required notation and recall basic concepts of multiobjective optimization and enclosures to define and motivate the concepts of local lower and upper bound sets. We follow the notation from  \cite{EichfelderHoff2026a,EichfelderHoff2026c}.

In the following, let $n, m \in \N$. We denote for a given set $D \subseteq \R^m$ by $D^\complement$, $\inner(D)$, $\cl(D)$, and $\bd(D)$ or $\partial D$, respectively, the complement w.r.t.\ $\R^m$, the interior, the closure, and the boundary of the set $D$. Note that for two sets $A, D \subseteq \R^m$ we have $\cl(A \cap D) \subseteq \cl(A) \cap \cl(D)$ and $\bd(D) = \cl(D) \cap \cl(D^\complement)$.
For $z, z' \in \R^m$ we understand $z \leq z'$ and $ z < z'$ componentwise and set $\R^m_+ := \set{z \in \R^m}{z \geq 0}$. We denote by $e \in \inner(\R^m_+)$ the all-ones vector.
We define by $\B(z,\lambda)$ the open ball and by $\Bar{\B}(z,\lambda)$ the closed ball at $z \in \R^m$ with radius $\lambda > 0$ w.r.t.\ the Euclidean norm $\| \cdot \|_2$. 
For two points $l, u \in \R^m$ we define the closed box $[l,u] := (\{l\} + \R^{m}_+) \cap (\{u\} - \R^m_+)$ and the open box $(l,u) := (\{l\} + \inner(\R^{m}_+)) \cap (\{u\} - \inner(\R^m_+))$. We call $l$ and $u$ the lower and upper bounds of these boxes. Note that we have $[l,u] = \cl(\inner([l,u]))$ for all $l, u \in \R^m$ with $l < u$. We recall the following notation from \cite{KlamrothLacourVanderpooten2015} for projections. For $z \in \R^m$, $\alpha \in \R$ and an index $i \in \{1,\dots,m\}$, we set
\begin{eqnarray}
z_{-i} & := & (z_1,\dots,z_{i-1},z_{i+1},\dots,z_m)^\top \mbox{ and } \notag \\
(\alpha,z_{-i}) & := & (z_1,\dots,z_{i-1},\alpha,z_{i+1},\dots,z_m)^\top. \notag
\end{eqnarray}

We are concerned with multiobjective optimization problems of type
\begin{align}
   \begin{array}{cc}
    \min\limits_{x \in \Omega} & f(x)
\end{array} \label{eq:MOP} \tag{MOP}
\end{align}
where $f \colon \R^n \rightarrow \R^m$ is a vector-valued objective function and $\Omega \subseteq \R^n$ is a nonempty feasible set. We recall some concepts from multiobjective optimization, according to \cite{Ehrgott2005,Jahn2011, SawaragiNakayamaTanino1985}.

First, we consider a set $S \subseteq \R^m$. A point $\bar{z} \in \R^m$ is called a minimal element of $S$ if it holds $\bar{z} \in S$ and $(\{ \bar z \} - (\R^m_+ \setminus \{ 0 \}) ) \cap S = \emptyset$, and a weakly minimal element of $S$ if it holds $\bar{z} \in S$ and $( \{ \bar z \} - \inner(\R^m_+) ) \cap S = \emptyset$. 
We denote the set of all minimal elements of $S$, the minimal set of $S$, by $\mins{S}$, and the set of all weakly minimal elements of $S$, the weakly minimal set of $S$, by $\wmins{S}$, and call $S + \R^m_+$ the upper image of $S$. Note that we have $\mins{S} = \mins{S + \R^m_+}$, $\wmins{S} = \wmins{S + \R^m_+} \cap S$, and $\mins{S} \subseteq \wmins{S} \subseteq \wmins{S + \R^m_+} \subseteq \bd(S + \R^m_+)$. 
We refer to sets resulting from different optimality concepts as optimal sets. 

We also recall the concept of maximal elements of a set, which we require for certain theoretical results. 
A point $\bar z \in \R^m$ is called a maximal element of $S$ if it satisfies $\bar{z} \in S$ and $(\{ \bar z \} + (\R^m_+ \setminus \{ 0 \})) \cap S = \emptyset$.
We denote the set of all maximal elements of $S$, the maximal set of $S$, by $\maxs{S}$.  

For a multiobjective optimization problem  \eqref{eq:MOP}, a point $\bar x \in \Omega$ is called (weakly) efficient of \eqref{eq:MOP} if $f(\bar x)$ is a (weakly) minimal element of $f(\Omega)$. 
In this case, the point $f(\bar x)$ is called (weakly) nondominated of \eqref{eq:MOP}. The set of all (weakly) nondominated points of \eqref{eq:MOP} is called the (weakly) nondominated set of \eqref{eq:MOP}.

The following results are formulated for a general set $S \subseteq \R^m$. However, they are easy to apply to multiobjective optimization problems \eqref{eq:MOP} using $S := f(\Omega)$, provided that the assumptions for $S = f(\Omega)$ are satisfied. For two points $z, z' \in \R^m$, we say that $z'$ dominates $z$ w.r.t.\ $\R^m_+$ if $z' \leq z$ and $z' \neq z$, and that $z'$ strictly dominates $z$ w.r.t.\ $\R^m_+$ if $z' < z$. We say that a set $D \subseteq \R^m$ is $\R^m_+$-closed if $D + \R^m_+$ is a closed set. Note that each compact set is $\R^m_+$-closed. For any set $D \subseteq \R^m$ the set $D + \inner(\R^m_+)$ is open and we have $(D + \inner(\R^m_+))^\complement = \cl((D + \R^m_+)^\complement)$.
Recall that each compact set $D \subseteq \R^m$ satisfies the domination properties $D \subseteq \mins{D} + \R^m_+$ and $D \subseteq \maxs{D} - \R^m_+$. A set $D \subseteq \R^m$ is stable if no element in this set dominates another. This means that for all $z^1, z^2 \in D$ we have $z^1 \notin \{ z^2 \} + (\R^m_+ \setminus \{ 0 \})$. 
For any set $D \subseteq \R^m$, the sets $\mins{D}$ and $\maxs{D}$ are stable. 

Furthermore, we recall the concepts of an enclosure and of lower and upper bound sets from \cite{EichfelderHoff2026a}.

\begin{definition}{(\cite[Definition 3.1]{EichfelderHoff2026a})} \label{def:enclosure} 
Let $L, U, D \subseteq \R^m$ be three sets.
\begin{itemize}
    \item[(a)] The set $L$ is called a lower bound set of $D$ if $D \subseteq L + \R^m_+$. \item[(b)] The set $U$ is called an upper bound set of $D$ if $D \subseteq U - \R^m_+$. 
    \item[(c)] The set $E(L, U) := (L + \R^m_+) \cap (U - \R^m_+)$ is called an enclosure  given $L$ and $U$.
    If $L$ is a lower bound set of $D$ and $U$ is an upper bound set of $D$, then we say that $E(L,U)$ is the enclosure of $D$ given $L$ and $U$.
\end{itemize}
\end{definition}

Due to \cite{EichfelderKirstMengStein2021}, for any sets $L,U \subseteq \R^m$, the enclosure $E(L,U)$ given $L$ and $U$ can be represented by a union of, possibly infinitely many, closed boxes via
\begin{align}
     E(L, U) = \bigcup\limits_{(l,u) \in L \times U, l \leq u }  [l, u]. \label{eq:enclosure_box_representation}
\end{align}
According to \cite[Proposition 3.3]{EichfelderHoff2026a} there is a similar characterization of the interior of such an enclosure $E(L,U)$ for $L, U \subseteq \R^m$ that is given by 
\begin{align}
    \inner(E(L,U)) = \bigcup\limits_{(l,u) \in L \times U, l < u}  (l, u) = (L + \inner(\R^m_+)) \cap (U - \inner(\R^m_+)). \label{eq:inner_enclosure_characterization}
\end{align}
As mentioned in \cite{EichfelderHoff2026a}, when dealing with warm-start strategies for enclosure algorithms, as in \cite{EichfelderWarnow2023}, and with approximation results of optimal sets, as in \cite{EichfelderStein2024}, the initial enclosures at the beginning of the algorithms need to have a nonempty interior and coincide with the closure of their interior. 
By \cite[Proposition 3.4]{EichfelderHoff2026a} shifting at least one of the bounding sets of a nonempty enclosure outwards by a strictly positive amount ensures that the resulting enclosure has a nonempty interior. Moreover, for finite bounding sets $L$ and $U$, if all the nonempty closed boxes in the representation \eqref{eq:enclosure_box_representation} of an enclosure have nonempty interiors, then the enclosure coincides with the closure of its interior, as stated in the subsequent proposition. 
According to \cite[Theorem 3.8]{EichfelderHoff2026a}, this can be achieved for enclosures by making sufficiently small shifts to the bounding sets of a given enclosure.

\begin{proposition}{(\cite[Proposition 3.5]{EichfelderHoff2026a})}  
\label{prop:closure_and_interior_of_enclosure}
Let $L', U' \subseteq \R^m$ be two nonempty, finite sets such that $\inner([l,u]) \neq \emptyset$ for all $l \in L'$ and $u \in U'$ with $l \leq u$. Then it holds that $E(L',U') = \cl(\inner(E(L',U')))$.
\end{proposition}

\section{Local lower and upper bound sets} \label{sec:generalized_local_bound_sets}

We first recall the concepts of local lower and upper bound sets and then present results on existence, uniqueness, finiteness, and further approximating properties. In addition to that, we examine their iterative computation along with properties for convergence proofs in approximation algorithms. 

\subsection{Basics for local lower and upper bound sets} \label{sec:basic_notion_generalized_local_bound_sets}

 First, we consider, as in \cite{EichfelderWarnow2023}, an arbitrary initial set $\Zb \subseteq \R^m$ with $\inner(\Zb) \neq \emptyset$ whose area is of interest. The assumption of such an initial set is essential for all enclosure-based algorithms and only those parts of the optimal sets being contained in the initial sets will be approximated by these enclosures. We are in particular interested in the initial set 
$\Zb$ being an enclosure consisting of a union of finitely many closed boxes similar to \cite[Assumption~4.3]{EichfelderWarnow2023} as those can result from starting heuristics, multiple-step approaches or warm-starting techniques. Then we will need the following assumption. 

\begin{assumption} \label{assump:initial_enclosure}
The initial enclosure $\Zb \subseteq \R^m$ is given as $\Zb := E(L',U')$ where $L', U' \subseteq \R^m$ are two nonempty, finite and stable sets such that $\inner(\Zb)$ is nonempty.
\end{assumption}

Note that the initial enclosure $\Zb$ is bounded under Assumption \ref{assump:initial_enclosure}. Furthermore, note that in the representation of an initial enclosure as in \eqref{eq:enclosure_box_representation}, there can be some bounds from the bounding sets that do not induce any nonempty, closed box. Although the set $\inner(\Zb)$ is assumed to be nonempty, there may be some nonempty closed boxes with empty interiors in the representation of the initial enclosure. Due to \cite[Proposition 3.2]{EichfelderHoff2026a} the stability of the bounding sets does not restrict the class of initial enclosures. 
Moreover, Proposition \ref{prop:closure_and_interior_of_enclosure} above provides a sufficient condition for $\Zb = \cl(\inner(\Zb))$.

\begin{figure}
\centering
\begin{minipage}{0.45\linewidth}
\begin{center}
    \begin{tikzpicture}[scale = 0.36]
\draw[thick] (-3,6) to (4.2,6) to (4.2,4.2) to (6,4.2) to (6,-3) to (-1.5,-3) to (-1.5,-1.5) to (-3,-1.5) to (-3,6);

\node (t1) at (5.5,3.5) {$\Zb$};

\node (w1) at (6,4.2) {};
\node (w2) at (4.2,6) {};
\node (w5) at (-3.5,6.5) {};

\node (w3) at  (-1.5,-3) {};
\node (w4) at (-3,-1.5) {};
\node (w6) at (6.5,-3.5) {};

\node (z1) at  (-0.5,1.5) {};
\node (z2) at (1.5,-0.5) {};
\filldraw[TUIl-grey] (z1) circle (5pt);
\filldraw[TUIl-grey] (z2) circle (5pt);
\node (w6) at (0.1,2) {$\kgrey{N}$};

\node (v1) at (-0.5,6) {};
\node (v2) at (1.5,1.5) {};
\node (v3) at (6,-0.5) {};
\draw[dash pattern=on 2pt off 3pt on 4pt off 4pt]( (-0.5,6) -- (-0.5,1.5) -- (1.5,1.5) -- (1.5,-0.5) -- (6,-0.5);

\fill[fill = blue, fill opacity = 0.2] (-3,6) to (-0.5,6) to (-0.5,1.5) to (1.5,1.5) to (1.5,-0.5) to (6,-0.5) to (6,-3) to (-1.5,-3) to (-1.5,-1.5) to (-3,-1.5) to (-3,6);
\node (s1) at (-0.8,-0.2) {$s(\kgrey{N})$}; 

\end{tikzpicture}
\end{center}
\end{minipage}
\begin{minipage}{0.45\linewidth}
\begin{center}
     \begin{tikzpicture}[scale = 0.36]

\draw[thick] (-3,6) to (4.2,6) to (4.2,4.2) to (6,4.2) to (6,-3) to (-1.5,-3) to (-1.5,-1.5) to (-3,-1.5) to (-3,6);

\node (t1) at (5.5,3.5) {$\Zb$};

\node (w1) at (6,4.2) {};
\node (w2) at (4.2,6) {};
\node (w5) at (-3.5,6.5) {};

\node (w3) at  (-1.5,-3) {};
\node (w4) at (-3,-1.5) {};
\node (w6) at (6.5,-3.5) {};

\node (z1) at  (-0.5,1.5) {};
\node (z2) at (1.5,-0.5) {};
\filldraw[TUIl-grey] (z1) circle (5pt);
\filldraw[TUIl-grey] (z2) circle (5pt);
\node (w6) at (0.1,2) {$\kgrey{N}$};

\node (v1) at (-0.5,6) {};
\node (v2) at (1.5,1.5) {};
\node (v3) at (6,-0.5) {};
\filldraw [TUIl-orange] (v1) circle (5pt);
\filldraw [TUIl-orange] (v2) circle (5pt);
\filldraw [TUIl-orange] (v3) circle (5pt);
\draw[dash pattern=on 2pt off 3pt on 4pt off 4pt]( (-0.5,6) -- (-0.5,1.5) -- (1.5,1.5) -- (1.5,-0.5) -- (6,-0.5);
\node (v9) at (3.1,1.5) {$\korange{U}(\kgrey{N})$};

\fill[fill = blue, fill opacity = 0.2]  (-3,6) to (-0.5,6) to (-0.5,-3) to (-1.5,-3) to (-1.5,-1.5) to (-3,-1.5) to (-3,6);
\fill[pattern=horizontal lines, dash pattern = on 2pt off 2pt on 2pt off 2pt, draw = black, thick, pattern color = TUIl-grey] (-3,6) to (-0.5,6) to (-0.5,-3) to (-1.5,-3) to (-1.5,-1.5) to (-3,-1.5) to (-3,6);
\fill[fill = blue, fill opacity = 0.2] (-3,1.5) to (1.5,1.5) to (1.5,-3) to (-1.5,-3) to (-1.5,-1.5) to (-3,-1.5) to (-3,1.5);
\fill[pattern=north east lines, dash pattern = on 2pt off 2pt on 2pt off 2pt, draw = black, very thick, pattern color = TUIl-grey] (-3,1.5) to (1.5,1.5) to (1.5,-3) to (-1.5,-3) to (-1.5,-1.5) to (-3,-1.5) to (-3,1.5);
\fill[fill = blue, fill opacity = 0.2] (6,-0.5) to (6,-3) to (-1.5,-3) to (-1.5,-1.5) to (-3,-1.5) to (-3,-0.5) to (6,-0.5);
\fill[pattern=vertical lines, dash pattern = on 2pt off 2pt on 2pt off 2pt, draw = black, pattern color = TUIl-grey] (6,-0.5) to (6,-3) to (-1.5,-3) to (-1.5,-1.5) to (-3,-1.5) to (-3,-0.5) to (6,-0.5);
\end{tikzpicture}
\end{center}
\end{minipage}
\caption{Lower search region $s(N)$ (in the left picture) and local upper bound set $U(N) \subseteq \R^m$ (in the right picture) given by a finite point set $N \subseteq \R^m$ w.r.t.\ an initial enclosure $\Zb \subseteq \R^m$ according to Definition \ref{def:generalized_local_upper_bound_set}.}
    \label{fig:generalized_local_upper_bound_set}
\end{figure}
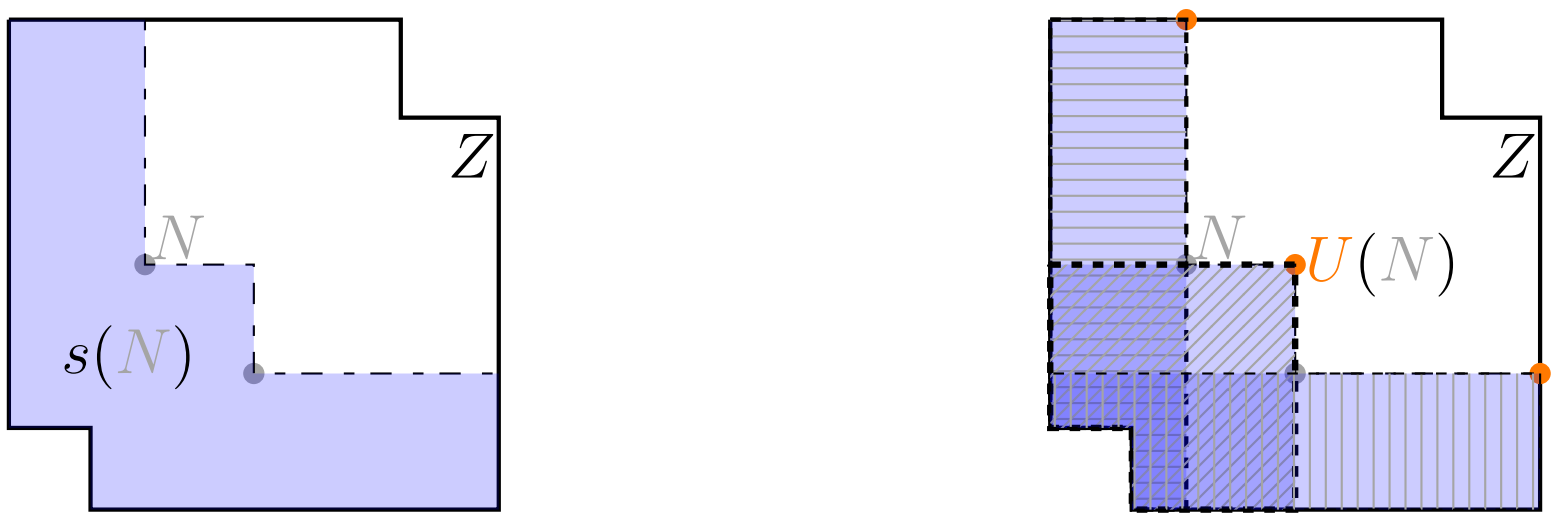

The lower search region given by a point set and an arbitrary initial set as defined next describes in enclosure-based approximation algorithms the area where further nondominated points can be found to improve the approximation. Local upper bound sets represent by the union of their induced lower search zones the lower search region. The local upper bound set is defined to be a stable set to reduce its size by excluding redundant lower search zones arising from comparable local upper bounds. The point set not being required to be located in the interior of the initial set allows flexibility in the development of enclosure algorithms, see \cite{EichfelderHoff2026c,EichfelderWarnow2023,Warnow2023}. Figure \ref{fig:generalized_local_upper_bound_set} illustrates the concepts of a lower search region, lower search zones, and a local upper bound set for an initial enclosure. Now we give the formal definitions for both local lower and upper bound sets.

\begin{definition} \label{def:generalized_local_upper_bound_set}
Let $\Zb \subseteq \R^m$ be a set with $\inner(\Zb) \neq \emptyset$ and let $N\subseteq \R^m$ be a set. The lower search region for $N$ w.r.t.\ $\Zb$ is $s(N) :=\set{z \in \inner(\Zb)}{\forall z' \in N \colon z' \not\leq z} = \inner(\Zb) \setminus (N+\R^m_+)$, and the lower search zone w.r.t.\ $\Zb$ for some $u \in \R^m$ is $c(u) :=  \set{z \in \inner(\Zb)}{z < u} = \inner(\Zb) \cap (\{u\}-\inner(\R^m_+))$.
A set $U=U(N) \subseteq \R^m$ is called a local upper bound set given $N$ w.r.t.\ $\Zb$ if
\begin{enumerate}
		\item[(i)] $s(N) = \bigcup_{u \in U(N)} c(u)$,
		\item[(ii)] $\forall u^1,u^2\in U(N) \colon u^1 \notin \{ u^2 \} + (\R^m_+ \setminus \{ 0 \})$.
\end{enumerate}
	    Each point $u \in U(N)$ is called a local upper bound given $N$ w.r.t.\ $\Zb$.
\end{definition}

\begin{definition} \label{def:generalized_local_lower_bound_set}
Let $\Zb \subseteq \R^m$ be a set with $\inner(\Zb) \neq \emptyset$ and let $M \subseteq \R^m$ be a set. The upper search region for $M$ w.r.t.\ $\Zb$ is $S(M) :=\set{z \in \inner(\Zb)}{\forall z' \in M \colon z' \not\geq z} = \inner(\Zb) \setminus (M-\R^m_+)$, and the upper search zone w.r.t.\ $\Zb$ for some $l \in \R^m$ is $C(l) :=  \set{z \in \inner(\Zb)}{z > l} = \inner(\Zb) \cap (\{l\}+\inner(\R^m_+))$.
A set $L=L(M) \subseteq \R^m$ is called a local lower bound set given $M$ w.r.t.\ $\Zb$ if
\begin{enumerate}
		\item[(i)] $S(M) = \bigcup_{l \in L(M)} C(l)$,
		\item[(ii)] $\forall l^1,l^2\in L(M) \colon l^1 \notin \{ l^2 \} + (\R^m_+ \setminus \{ 0 \})$.
		\end{enumerate}
	    Each point $l \in L(M)$ is called a local lower bound given $M$ w.r.t.\ $\Zb$.
\end{definition}

In this paper, we focus on the properties of the more frequently used local upper bound sets. We provide the analogous results for local lower bound sets, only in case those cannot be easily transferred.

Definition \ref{def:generalized_local_upper_bound_set} implies $ s(N) \cap N = \emptyset$. Depending on the position of the point set $N$, the lower search region $s(N)$ can be empty. For example, consider $\Zb := [0,1]^2$ and $N := \{ (0,0)^\top \} $, which lead to $s(N) = \emptyset$. We provide conditions under which the lower search region is nonempty: 

\begin{proposition} \label{prop:lower_search_region_is_nonempty}
Let $\Zb \subseteq \R^m$ be a set with $\inner(\Zb) \neq \emptyset$, let $N \subseteq \R^m$ be a set with $N \subseteq \mins{N} + \R^m_+$, and let $\mins{N} \subseteq \inner(\Zb)$. Then the lower search region $s(N)$ is nonempty. 
\end{proposition}

\begin{proof}
First, let $N$ be empty. As $\inner(\Zb)$ is nonempty, the lower search region $s(N) = \inner(\Zb)$ is nonempty. 
Next, let $N$ be nonempty. Let $\bar{z} \in N$. Because $N \subseteq \mins{N} + \R^m_+$, there exists a point $z \in \mins{N}$ with $z \leq \bar{z}$. As $z \in \mins{N} \subseteq \inner(\Zb)$,
we find a $\lambda > 0$ such that $\hat{z} = z - \lambda e \in \inner(\Zb)$ and we get $\hat{z} \leq z$ and $\hat{z} \neq z$. We prove $\hat{z} \in (N + \R^m_+)^\complement$ by contradiction. We assume that $\hat{z} \in N + \R^m_+$. Then there exists $z' \in N$ such that $z' \leq \hat{z}$. It follows that $z' \leq z$ and $z' \neq z$. This contradicts $z \in \mins{N}$ and we get $\hat{z} \in \inner(\Zb) \cap (N + \R^m_+)^\complement = s(N)$.  
\end{proof}

Note that in Proposition \ref{prop:lower_search_region_is_nonempty} the assumption of the domination property $N \subseteq \mins{N} + \R^m_+$ is in particular satisfied for compact sets $N$ and thus for finite sets $N$.

When for some set $N \subseteq \R^m$ the lower search region $s(N)$ is empty, then the set $U(N) := \emptyset$ is a valid local upper bound set. But whenever $s(N)$ is nonempty, as, for example, under the condition of Proposition \ref{prop:lower_search_region_is_nonempty}, then by property (i) of  Definition \ref{def:generalized_local_upper_bound_set} each local upper bound set $U(N)$ given $N$ w.r.t.\ $\Zb$ is nonempty. We emphasize that Definition \ref{def:generalized_local_upper_bound_set} allows the lower search zones induced by the local upper bound set to be empty.
Consequently, points that induce an empty lower search zone and that are compatible with property (ii) of Definition \ref{def:generalized_local_upper_bound_set} can be
removed from or, analogously, added to local upper bound sets without violating property (i) of Definition \ref{def:generalized_local_upper_bound_set}:

\begin{proposition} \label{prop:extending_GLUB}
Let $\Zb \subseteq \R^m$ be a set with $\inner(\Zb) \neq \emptyset$, let $N \subseteq \R^m$ be a set, let $U(N) \subseteq \R^m$ be a local upper bound set given $N$ w.r.t.\ $\Zb$, and let $\bar{u} \in U(N)$ satisfy $c(\bar{u}) = \emptyset$. Then $\widetilde{U} := U(N) \setminus \{ \bar u \}$ is a local upper bound set given $N$ w.r.t.\ $\Zb$.
\end{proposition}

\begin{proof}
This follows directly from Definition \ref{def:generalized_local_upper_bound_set}.
\end{proof}

As a consequence of the initial set being arbitrary, local upper bound sets need not be unique and can be infinite, non-closed, and unbounded; see also \cite{EichfelderHoff2026c,EichfelderWarnow2023}. Moreover, for some $\bar{u} \in \R^m$, the point $\bar{u}$ does not need to satisfy $\bar{u} \in \cl(c(\bar{u}))$, and $\cl(c(\bar{u}))$ may not have the structure $\cl(c(\bar{u})) = (\{ \bar{u} \} - \R^m_+) \cap \Zb$. We illustrate the impact of initial sets being allowed to be arbitrary sets with the following example. The two balls selected there might be the regions of interest, which might contain the nondominated set of a multiobjective optimization problem after a first exploration of the nondominated set with some initializing algorithm.

\begin{example}
\label{ex:generalized_local_upper_bound_set_search_zone}
We consider the set $\Zb := B_1 \cup B_2$ with $B_1 := \bar{\B}((3,3)^\top,2)$ and $B_2 := \bar{\B}((7,2)^\top,1)$ and select $N := \emptyset$.  Note that $\inner(\Zb) \neq \emptyset$ and $\Zb = \cl(\inner(\Zb))$. The set 
\begin{align}
\begin{array}{rcl}
   U := \maxs{\Zb} = \left( \set{z \in \partial B_1 }{z \geq (3,3)^\top} \setminus \{ (5,3)^\top \} \right) \cup \set{z \in \partial B_2}{z \geq (7,2)^\top}
\end{array} \notag
\end{align}
is a bounded, non-closed, infinite local upper bound set. 
In addition to that, we define the set $\widetilde{U} := \set{ (1,5)^\top + t (-1,1)^\top \in \R^2}{t > 0}$. Note that $\widetilde{U}$ is neither finite, closed, nor bounded, that $c(\Tilde{u}) = \emptyset$ for all $\tilde{u} \in \widetilde{U}$, and that $\Tilde{u}^1 \notin \{ \Tilde{u}^2 \} + (\R^2_+ \setminus \{ 0 \})$ for all $\Tilde{u}^1, \Tilde{u}^2 \in \widetilde{U} \cup U$ with $\tilde{u}^1 \neq \tilde{u}^2$.
The set $U' :=  U \cup \widetilde{U}$ is an unbounded, non-closed, infinite local upper bound set given $N$ w.r.t.\ $\Zb$.
Moreover, the set $U'' :=  U \setminus \{ (3,5)^\top, (7,3)^\top, (8,2)^\top \}$ is also a local upper bound set given $N$ w.r.t.\ $\Zb$. Furthermore, for $\bar{u} := (6,2)^\top \in \Zb \setminus U$ we have $c(\bar{u}) \neq \emptyset$, but $\bar{u} \notin \cl(c(\bar{u}))$ and $\cl(c(\bar{u})) = \set{z \in B_1}{z_2 \leq 2} \subsetneq (\{ \bar{u} \} - \R^2_+) \cap \Zb = \set{z \in B_1}{z_2 \leq 2} \cup \{ (6,2)^\top  \}$. This setting is visualized in Figure \ref{fig:generalized_local_upper_bound_set_search_zone}.
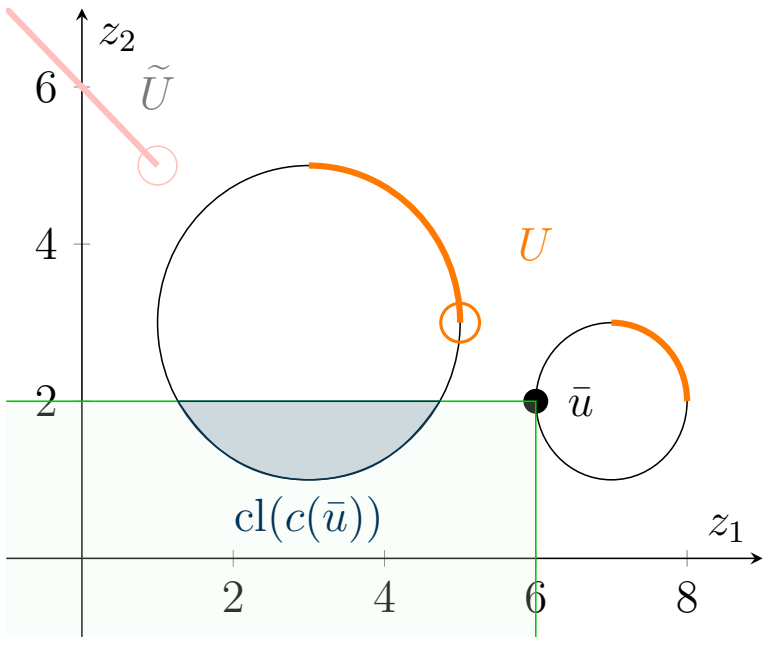
\begin{figure}[htbp]
    \centering
   \begin{tikzpicture}[scale = 0.73] 
\begin{scope}   
\begin{axis}[
    xmin = -1, xmax = 9,
    ymin = -1, ymax = 7,
    axis lines = center,
    xlabel = \(z_1\),
    ylabel = {\(z_2\)},
]

\draw[] (3,5) to[out = 180, in = 90] (1,3) to[out = 270, in = 180] (3,1) to[out = 0, in = 270] (5,3) to[out = 90, in = 0] (3,5);

\draw[] (7,3) to[out = 180, in = 90] (6,2) to[out = 270, in = 180] (7,1) to[out = 0, in = 270] (8,2) to[out = 90, in = 0] (7,3);

\draw[ultra thick, TUIl-orange] (5,3) to[out = 90, in = 0] (3,5);
\draw[ultra thick, TUIl-orange] (8,2) to[out = 90, in = 0] (7,3);
\draw[TUIl-orange, thick] (5,3) circle (5pt);
\node[] at (6,4) {$\korange{U}$};

\node (p1) at (6,2) {};
\filldraw[black] (p1) circle (3pt);
\node[label = right:{{$\bar{u}$}}] at (6,2) {};

\filldraw[draw = none, fill = TUIl-green!10, fill opacity = 0.2] (6,2) -- (6,-1) -- (-1,-1) -- (-1,2) -- (6,2);
\draw[draw = TUIl-green] (6,-1) -- (6,2) -- (-1,2);

\node[] at (3,0.5) {$\kblue{\cl(c(\bar{u}))}$};

\filldraw[draw = TUIl-textblue, fill = TUIl-textblue!90, fill opacity = 0.2] (3,1) to[out = 0, in = 237] (4.73,2) to[out = 180, in = 0] (1.27,2) to[out = 303, in = 180]  (3,1);

\draw[pink, ultra thick] (-1,7) -- (1,5);
\draw[pink] (1,5) circle (5pt);
\node[] at (1,6) {$\kpink{\widetilde{U}}$};

\end{axis}
\end{scope}
  
\end{tikzpicture}
   \caption{Illustration of the local upper bound set $U$, the set $\widetilde{U}$ and the set $\cl(c(\bar{u}))$ from Example \ref{ex:generalized_local_upper_bound_set_search_zone}.
   }
\label{fig:generalized_local_upper_bound_set_search_zone}
\end{figure}

\end{example}

\subsection{Existence and a uniqueness criterion} 
\label{sec:characterization_existence_uniqueness_generalized_local_upper_bound_sets}

In this section, we discuss the existence and uniqueness of local upper bound sets w.r.t.\ arbitrary initial sets. First, we are concerned with the existence of local upper bound sets. Therefore, we need the following lemma that can be shown analogously to \cite[Lemma 3.15]{EichfelderUlus2026}. For that reason, we omit the proof here.

\begin{lemma} \label{lem:obs_for_thm} Let $\Zb \subseteq \R^m$ be a set with $\inner(\Zb) \neq \emptyset$ and let $N \subseteq \R^m$ be a set. Then it holds $\inner(N+\R^m_+) \cap \cl(s(N)) = \emptyset$ and, if in addition $\Zb = \cl(\inner(\Zb))$ and $N$ is an $\R^m_+$-closed set, then it holds $\Zb \setminus (N+\R^m_+) \subseteq \cl(s(N))$. 
\end{lemma}

Recall that compact and thus in particular finite sets $N$ are $\R^m_+$-closed sets.

The subsequent theorem yields conditions for the existence of a local upper bound set. Its proof is based on \cite[Theorem 3.16]{EichfelderUlus2026}, which provides an existence result for initial sets being boxes and the partial ordering being introduced by a closed, pointed, solid ordering cone. A related existence result for initial enclosures with compact bounding sets and general ordering cones has very recently been obtained in \cite[Lemma 2.13]{Warnow2026} for finite and stable point sets contained in the interior of the initial enclosure.
Note that, unlike in \cite{EichfelderUlus2026}, here it is not ensured that all lower search zones are nonempty. However, we will provide in Proposition \ref{prop:lower_search_zone_is_nonempty_max} a setting in which all lower search zones are nonempty. 

\begin{theorem} \label{thm:existence_generalized_local_upper_bound_set}
Let $\Zb \subseteq \R^m$ be a bounded set with $\inner(\Zb) \neq \emptyset$ and $\Zb = \cl(\inner(\Zb))$, let $N \subseteq \R^m$ be an $\R^m_+$-closed set, and set $U := \maxs{\cl(s(N))}$. Then $U \subseteq \Zb$ is a local upper bound set given $N$ w.r.t.\ $\Zb$.
\end{theorem}

\begin{proof}
When the lower search region $s(N)$ is empty, then $U := \maxs{\cl(s(N))} = \emptyset$ satisfies Definition \ref{def:generalized_local_upper_bound_set}. Thus, let now the lower search region $s(N)$ be nonempty. Note that we have $U = \maxs{\cl(s(N))} \subseteq \cl(s(N)) \subseteq \cl(\inner(\Zb)) = \Zb$. 

First, we verify that $U$ satisfies condition (i) of Definition \ref{def:generalized_local_upper_bound_set}. 
Let $\bar{z}  \in s(N) \subseteq \inner(\Zb)$. Because $N$ is $\R^m_+$-closed, the set $s(N)$ is open and there exists some $\tilde{u} \in s(N)$ such that $\tilde{u} - \bar{z} \in \inner(\R^m_+)$. As $\Zb$ is bounded, the set $\cl(s(N))$ is compact and it holds $\cl(s(N)) \subseteq \maxs{\cl(s(N))} - \R^m_+ = U - \R^m_+$. Hence, for $\tilde{u} \in \cl(s(N))$, there exists some $\bar{u} \in U$ such that $\tilde{u} \in \{ \bar{u} \} - \R^m_+$. It follows that $
\bar{z} \in \{ \tilde{u} \} - \inner(\R^m_+) \subseteq \{ \bar{u} \} - \inner(\R^m_+)$. We obtain $\bar{z} \in c(\bar{u}) \subseteq \bigcup_{u \in U} c(u)$. 

Next, let $\bar{z} \in c(\bar{u}) \subseteq \inner(\Zb)$ for some $\bar{u} \in U$. We have $\bar{u} \in U \subseteq \cl(s(N))$. 
We assume that $\bar{z} \notin s(N)$. If $N$ is empty, then $\bar{z} \in \inner(\Zb)$ yields a contradiction. For a nonempty set $N$, there exists some $z \in N$ such that $z \leq \bar{z}$. As $\bar{z} \in c(\bar{u})$, we get $\bar{z} < \bar{u}$. This implies $z < \bar{u}$ and hence $\bar{u} \in N + \inner(\R^m_+) = \inner(N + \R^m_+)$. By Lemma \ref{lem:obs_for_thm}, this contradicts $\bar{u} \in \cl(s(N))$. 

Second, we check that $U$ satisfies condition (ii) of Definition \ref{def:generalized_local_upper_bound_set}. We assume the contrary and find $u^1, u^2 \in U \subseteq \cl(s(N))$ that satisfy $u^1 \in \{ u^2 \} + (\R^m_+ \setminus \{ 0 \})$. This implies
$u^1 \in (\{ u^2 \} + (\R^m_+ \setminus \{ 0 \})) \cap \cl(s(N))$, a contradiction to $u^2$ being a maximal element of the set $\cl(s(N))$. 
\end{proof}

We noticed in Example \ref{ex:generalized_local_upper_bound_set_search_zone} that local upper bound sets are generally not unique. However, if we restrict the class of local upper bound sets, then we get uniqueness within the class. In particular, we need that each local upper bound is contained in the closure of its induced lower search zone. If the closure of a lower search zone contains its inducing point, then the lower search zone is nonempty. This statement is trivial. The converse statement is, in general, not true (see Example \ref{ex:generalized_local_upper_bound_set_search_zone}), but holds for points in initial enclosures, see the next lemma. In the proof of the subsequent lemma, we use for an initial enclosure $\Zb$ the following characterization of the lower search zones $c(\bar{u})$ for $\bar{u} \in \Zb$ that is similar to \cite[Remark 3.7]{EichfelderUlus2026}.

\begin{remark} \label{rem:characterization_search_zone_enclosure}
Let $\Zb \subseteq \R^m$ be an initial enclosure as in Assumption \ref{assump:initial_enclosure} and $\bar{u} \in \Zb$. Because $\bar{u} \in \Zb \subseteq U' - \R^m_+$, it follows $\{ \bar{u} \} - \inner(\R^m_+) \subseteq U' -  \inner(\R^m_+)$. Since $\inner(\Zb) = (L' + \inner(\R^m_+)) \cap (U' - \inner(\R^m_+))$, the lower search zone $c(\bar{u}) = \inner(\Zb) \cap (\{ \bar{u} \} - \inner(\R^m_+))$ reduces to $c(\bar{u}) = (L' + \inner(\R^m_+)) \cap (\{ \bar{u} \} - \inner(\R^m_+))$.  
\end{remark}

\begin{lemma} \label{lem:closure_of_lower_search_zones} Let $\Zb \subseteq \R^m$ be an initial enclosure as in Assumption \ref{assump:initial_enclosure} and let $\bar u \in \Zb$ with $c(\bar{u}) \neq \emptyset$. Then it holds $\bar{u} \in \cl(c(\bar{u}))$.
\end{lemma}

\begin{proof}
Let $\bar u \in \Zb$ satisfy $c(\bar{u}) \neq \emptyset$. Then, with Remark \ref{rem:characterization_search_zone_enclosure} there exists a point $\bar{z} \in c(\bar{u}) = (\{ \bar{u} \} - \inner(\R^m_+)) \cap (L' + \inner(\R^m_+))$. Thus we find some $l' \in L'$ with $l' < \bar{z} < \bar{u}$. This implies $\bar{u} - l' \in \inner(\R^m_+)$. We set $z^k := \bar{u} - (1/(k+1))(\bar{u} - l') \in (l',\bar{u}) \subseteq \inner(\Zb)$ and obtain $z^k \in c(\bar{u})$ for all $k \in \N$ as well as $\lim_{k \rightarrow \infty} z^k = \bar{u}$. This means that $\bar{u} \in \cl(c(\bar{u}))$.
\end{proof}

Now, we are able to formulate a uniqueness result for closed local upper bound sets w.r.t.\ bounded initial sets and arbitrary point sets $N$.
According to Example \ref{ex:generalized_local_upper_bound_set_search_zone} for an arbitrary initial set, the local upper bound set does not need to be closed. However, we will show in Corollary \ref{cor:finite_generalized_local_upper_bound_set_enclosure} that,
under additional assumptions on the initial enclosure and the point set, local upper bound sets contained in the initial enclosure are finite and thus closed.

\begin{theorem} \label{thm:generalized_local_upper_bound_set_unique}
Let $\Zb \subseteq \R^m$ be a bounded set with $\inner(\Zb) \neq \emptyset$, let $N \subseteq \R^m$ be a set, let $U(N) \subseteq \Zb$ be a closed local upper bound set given $N$ w.r.t.\ $\Zb$ such that $u \in \cl(c(u))$ for all $u \in U(N)$, and let $U'(N) \subseteq \Zb$ be a closed local upper bound set given $N$ w.r.t.\ $\Zb$ such that $u' \in \cl(c(u'))$ for all $u' \in U'(N)$. Then it holds $U(N) = U'(N)$. 
\end{theorem}

\begin{proof}
Due to symmetry, it suffices to show $U(N) \subseteq U'(N)$. Let $\bar u \in U(N)$. We have $\bar{u} \in \cl(c(\bar{u}))$. Thus, there exists a sequence $(z^k)_{k \in \N} \subseteq c(\bar{u})$ with $\lim_{k \rightarrow \infty} z^k = \bar{u}$. Because the sets $U(N)$ and $U'(N)$ both fulfill property (i) of Definition \ref{def:generalized_local_upper_bound_set}, it holds 
\begin{align}
    z^k \in c(\bar u) \subseteq \bigcup\limits_{u \in U(N)} c(u) = s(N) = \bigcup\limits_{u' \in U'(N)} c(u') \notag 
\end{align}
for all $k \in \N$. For all $k \in \N$ we find a point $\bar{u}^{',k} \in U'(N)$ such that $z^k \in c(\bar{u}^{',k})$. This implies for all $k \in \N$ that $z^k \leq \bar{u}^{',k}$. Because $U'(N) \subseteq \Zb$ is closed and  $\Zb$ is bounded, the set $U'(N)$ is compact. Thus, there exists a subsequence $(\bar{u}^{',k_\ell})_{\ell \in \N} \subseteq U'(N)$ that converges to a point $\bar{u}' \in U'(N)$. We obtain $\bar{u} = \lim_{\ell \rightarrow \infty} z^{k_\ell} \leq \lim_{\ell \rightarrow \infty} \bar{u}^{',k_\ell} = \bar{u}'$.
A similar argument as before shows that for $\bar{u}' \in U'(N)$ we find a point $\bar{u}'' \in U(N)$ with $\bar{u}' \leq \bar{u}''$. We have $\bar{u} \leq \bar{u}' \leq \bar{u}''$. 
If $\bar{u} \neq \bar{u}''$, then, as $\bar{u}, \bar{u}'' \in U(N)$, the inequality $\bar{u} \leq \bar{u}''$ contradicts condition (ii) of
Definition \ref{def:generalized_local_upper_bound_set}. 
Thus, let $\bar u = \bar{u}''$. From $\bar{u} \leq \bar{u}' \leq \bar{u}'' = \bar{u}$ it follows that $\bar{u} = \bar{u}' \in U'(N)$.  
\end{proof}

\subsection{Finiteness and uniqueness for initial sets being enclosures} 
\label{sec:characterization_existence_uniqueness_generalized_local_upper_bound_sets_enclosures}

We want to examine the applicability of Theorem \ref{thm:generalized_local_upper_bound_set_unique} to local upper bound sets that are given by a finite point set $N \subseteq \inner(\Zb)$ and by an initial enclosure $\Zb \subseteq \R^m$ as in Assumption \ref{assump:initial_enclosure} with $\Zb = \cl(\inner(\Zb))$. Therefore, we first analyze the properties of the set $\maxs{\cl(s(N))}$ in this context, which by Theorem \ref{thm:existence_generalized_local_upper_bound_set} is a local upper bound set. To apply Theorem \ref{thm:generalized_local_upper_bound_set_unique}, we have to show that 
the set $\maxs{\cl(s(N))}$ is closed and that the closure of each of its lower search zones contains the corresponding local upper bound. In fact, we will show that this set is finite.
Afterwards, we show that each local upper bound set $U(N) \subseteq \Zb$ coincides with the set $\maxs{\cl(s(N))}$. 
Hence, the local upper bound set derives its properties such as finiteness and uniqueness from the set $\maxs{\cl(s(N))}$. 

We need the following lemma that allows us to select for each point in the initial enclosure a closed box with nonempty interior that contains the given point.

\begin{lemma} \label{lem:existence_of_an_open_box}
Let $\Zb \subseteq \R^m$ be an initial enclosure as in Assumption \ref{assump:initial_enclosure} with $\Zb = \cl(\inner(\Zb))$. Then for each $\bar{z} \in \Zb$ there exist $l' \in L'$ and $u' \in U'$ with $l' \leq \bar{z} \leq u'$ and $l' < u'$.
\end{lemma}

\begin{proof}
In view of \eqref{eq:enclosure_box_representation}, the difficulty lies in showing $l' < u'$. Because \eqref{eq:inner_enclosure_characterization} holds and $L'$ and $U'$ are finite sets, we get
\begin{align}
    \Zb = \cl(\inner(\Zb)) = \cl\left( \bigcup\limits_{(l,u) \in L' \times U', l < u}  (l, u) \right) = \bigcup\limits_{(l,u) \in L' \times U', l < u}  [l, u]. \notag 
\end{align}
Thus, for each $\bar{z} \in \Zb$, we find $l' \in L'$ and $u' \in U'$ with $l' \leq \bar{z} \leq u'$ and $l' < u'$. 
\end{proof}

Using this lemma, one can show that the set $\maxs{\cl(s(N))}$ has only nonempty lower search zones. 
As a consequence, by Lemma \ref{lem:closure_of_lower_search_zones}, the closure of each lower search zone induced by the local upper bounds of this set contains the corresponding point. The proof of the following proposition is similar to that of \cite[Theorem 3.16]{EichfelderUlus2026}, where the initial set was assumed to be a box. However, since the initial enclosure considered here need not be convex, an additional argument based on Lemma \ref{lem:existence_of_an_open_box} is required. We therefore include the proof. 

\begin{proposition} \label{prop:lower_search_zone_is_nonempty_max}
Let $\Zb \subseteq \R^m$ be an initial enclosure as in Assumption \ref{assump:initial_enclosure} with $\Zb = \cl(\inner(\Zb))$, let $N \subseteq \inner(\Zb)$ be a finite set, and set $U := \maxs{\cl(s(N))}$. Then the lower search zone $c(\bar{u})$ is nonempty for all $\bar{u} \in U$. 
\end{proposition}

\begin{proof}
We prove the assertion by contradiction and suppose that there exists a $\bar{u} \in U \subseteq \Zb$ such that the lower search zone $c(\bar{u})$ is empty. Note that, as $\bar{u} \in U \subseteq Z$, by Remark \ref{rem:characterization_search_zone_enclosure} it follows that
\begin{align}
 ( \{ \bar{u} \} - \inner(\R^m_+) ) \cap ( L' + \inner(\R^m_+)) =  c(\bar{u}) = \emptyset. \notag
\end{align}
If $\bar{u} \in L' + \inner(\R^m_+)$, then we find $\bar{l} \in L'$ with $\bar{l} < \bar{u}$ and the point $\bar{u} - 0.5(\bar{u} - \bar{l}) \in c(\bar{u})$  contradicts $c(\bar{u}) = \emptyset$.
Thus, we can assume $\bar{u} \notin L' + \inner(\R^m_+)$. Because $\bar{u} \in \Zb$, by Lemma \ref{lem:existence_of_an_open_box} we find $l' \in L'$ and $u' \in U'$ with $l' \leq \bar{u} \leq u'$ and $l' < u'$. Since $\bar{u} \notin L' + \inner(\R^m_+)$, we have $\bar{u} \neq u'$ and define the direction $d \in \R^m_+ \setminus \{ 0 \}$ by
$d := u' - \bar{u}$. We define the line segment between the points $\bar{u}$ and $u'$ by the continuous map $\bar{z} \colon [0,1] \rightarrow \Zb$, $\bar{z}(\lambda) := \bar{u} + \lambda d$. As $\bar{u}, u' \in [l',u']$ holds and as the box $[l',u']$ is convex, we get for all $\lambda \in [0,1]$ that $\bar{z}(\lambda) \in [l',u'] \subseteq \Zb$.
If $N = \emptyset$, then we set $\bar{\lambda} := 1$ and 
for all $\lambda \in [0,\bar{\lambda}]$ we have 
\begin{align}
    \bar{z}(\lambda) \in [l',u'] = [l',u'] \cap (N + \R^m_+)^\complement. \notag 
\end{align}
Otherwise, let $N \neq \emptyset$. We have $\bar{u} \notin N + \R^m_+$ because this would otherwise, as $N \subseteq L' + \inner(\R^m_+)$, contradict $\bar{u} \notin L' + \inner(\R^m_+)$. Because $N$ is finite, the set $(N + \R^m_+)^\complement$ is open. This means that there exists some $\bar{\lambda} \in (0,1]$ such that $\bar{\B}(\bar{u},\bar{\lambda} \| d \|_2) \subseteq (N + \R^m_+)^\complement$. For all $\lambda \in [0,\bar{\lambda}]$ it holds 
$\bar{z}(\lambda) \in [l',u'] \cap (N + \R^m_+)^\complement$.
In both cases, $N = \emptyset$ and $N \neq \emptyset$, it follows by Lemma \ref{lem:obs_for_thm} for all $\lambda \in [0,\bar{\lambda}]$ that
\begin{align}
     \bar{z}(\lambda) \in [l',u'] \cap (N + \R^m_+)^\complement \subseteq \Zb \cap (N + \R^m_+)^\complement \subseteq \cl(s(N)). \notag 
\end{align}
We set $z' := \bar{z}(\bar{\lambda}) \in \cl(s(N))$. 
We conclude
\begin{align}
    z' = \bar{u} + \bar{\lambda} d \in \{ \bar{u} \} + (\R^m_+ \setminus \{ 0 \}),  \notag 
\end{align}
which contradicts the fact that $\bar{u} \in U$ is a maximal element of $\cl(s(N))$.
\end{proof}    

Finally, to apply Theorem \ref{thm:generalized_local_upper_bound_set_unique} we need closed local upper bound sets. In the following, we show that the set $\maxs{\cl(s(N))}$ is finite. 
Therefore, we require a connection between the components of the points in the set $\maxs{\cl(s(N))}$ given the finite point set $N$ and the components of another suitable finite set $\check{N}$. We extend thereby the concepts from \cite{KlamrothLacourVanderpooten2015} developed for initial sets being boxes to our setting. We consider an initial enclosure $\Zb = E(L',U')$ as in Assumption \ref{assump:initial_enclosure} with the nonempty, finite, and stable sets $L'$ and $U'$. 
To remove bounds that do not contribute to any nonempty box of the initial enclosure, we define the nonempty and finite sets 
\begin{align}
    \widetilde{L}' := \set{l \in L'}{\exists u \in U' \colon l \leq u} \mbox{ and } \widetilde{U}' := \set{u \in U'}{\exists l \in L' \colon l \leq u} \label{eq:bound_set_initial_enclosure_tilde}
\end{align}
and get $E(L',U') = E(\widetilde{L}',\widetilde{U}')$. For each $(\tilde{l},\tilde{u}) \in \widetilde{L}' \times \widetilde{U}'$ with $\tilde{l} \leq \tilde{u}$ we consider for each $i \in \{1,\dots,m\}$ the dummy point
\begin{align}
    \check{d}^i(\tilde{l},\tilde{u}) := ( \tilde{u}_i, \tilde{l}_{-i}) = (\tilde{l}_1, \dots,\tilde{l}_{i - 1}, \tilde{u}_{i}, \tilde{l}_{i+1}, \dots, \tilde{l}_m)^\top \notag 
\end{align}
w.r.t.\ the nonempty, closed box $[\tilde{l},\tilde{u}]$. By adding the dummy points to the point set $N$, we obtain the so-called lower extension $\check{N} \subseteq \R^m$ of the point set $N$ w.r.t.\ the initial enclosure $\Zb$ by
\begin{align}
    \check{N} := N \cup \left( \bigcup\limits_{i \in \{1,\dots,m\}} \bigcup\limits_{(\tilde{l},\tilde{u}) \in \widetilde{L}' \times \widetilde{U}', \tilde{l} \leq \tilde{u}} \{ \check{d}^i(\tilde{l},\tilde{u}) \} \right). \label{eq:lower_extension_initial_enclosure}
\end{align}
As $L', U'$ and $N$ are finite and as $\inner(\Zb) \neq \emptyset$, the set $\check{N}$ is nonempty and finite.
For a box $\Zb$ with $\inner(\Zb) \neq \emptyset$ the dummy points and the lower extension coincide with those from \cite{KlamrothLacourVanderpooten2015}, and we refer to \cite{EichfelderHoff2026c} for an example. 

To establish this relationship, we need the following characterization of the set $\cl(s(N))$.

\begin{proposition} \label{proposition:closure_of_lower_search_regions}
Let $\Zb \subseteq \R^m$ be an initial enclosure as in Assumption \ref{assump:initial_enclosure} with $\Zb = \cl(\inner(\Zb))$, let $N \subseteq L' + \inner(\R^m_+)$ and let $N$ be an $\R^m_+$-closed set, i.e., $N + \R^m_+$ is closed. Then it holds 
\begin{align}
   \cl(s(N)) = \cl((N + \R^m_+)^\complement \cap \inner(\Zb)) = \cl((N + \R^m_+)^\complement) \cap \Zb. \notag 
\end{align}
\end{proposition}

\begin{proof} By definition, we have $\cl(s(N)) = \cl((N + \R^m_+)^\complement \cap \inner(\Zb))$. First, because $\Zb = \cl(\inner(\Zb))$ holds, we get from that
\begin{align}
    \cl(s(N)) \subseteq \cl((N + \R^m_+)^\complement) \cap \cl(\inner(\Zb)) = \cl((N + \R^m_+)^\complement) \cap \Zb. \notag 
\end{align}
For the reverse inclusion, let $\bar{z} \in  \cl((N + \R^m_+)^\complement) \cap \Zb$. First, let $\bar{z} \notin N + \R^m_+$. 
Because $N$ is $\R^m_+$-closed and $\Zb = \cl(\inner(\Zb))$, by Lemma \ref{lem:obs_for_thm}, we obtain $\bar{z} \in \cl(s(N))$. 

Next, let $\bar{z} \in N + \R^m_+$. From $N \subseteq L' + \inner(\R^m_+)$ it follows with $\bar{z} \in \Zb$ that there exist $l \in L'$ and $u \in U'$ with $l < \bar{z} \leq u$. We consider the sequence $(z^k)_{k \in \N}$ defined by $z^k := \bar{z} - (1/k)e$ for all $k \in \N$ and we have $\lim_{k \rightarrow \infty} z^k = \bar{z}$. For sufficiently large $k$, we get $l < z^k < u$, 
and thus $z^k \in \inner(\Zb)$. For these $k$ we also have $z^k \in (N + \R^m_+)^\complement$ because otherwise, we would obtain from $\bar{z} = z^k + (1/k)e \in (N + \R^m_+) + \inner(\R^m_+) = N + \inner(\R^m_+)$ a contradiction to $\bar{z} \in \cl((N + \R^m_+)^\complement) = (N + \inner(\R^m_+))^\complement$. 
Hence, we get $\bar{z} \in \cl((N + \R^m_+)^\complement \cap \inner(\Zb)) = \cl(s(N))$.
\end{proof}

Note that in Proposition \ref{proposition:closure_of_lower_search_regions} compact and thus in particular finite sets $N$ are $\R^m_+$-closed sets.

We establish a relationship between the components of the points in the set $\maxs{\cl(s(N))}$ and those of the lower extension $\check{N}$. The proof uses ideas from \cite[Proposition 4.1]{KlamrothLacourVanderpooten2015} and \cite{EichfelderHoff2026c}. We make use of the fact that by Lemma \ref{lem:existence_of_an_open_box} we can restrict ourselves to a suitable box. Because we have not yet established the closedness of the set $\maxs{\cl(s(N))}$,  the required contradiction is, in contrast to \cite{EichfelderHoff2026c,KlamrothLacourVanderpooten2015}, obtained by $\maxs{\cl(s(N))}$ being a maximal set.

\begin{proposition} \label{prop:generalized_local_upper_bound_lower_extension_max} 
Let $\Zb \subseteq \R^m$ be an initial enclosure as in Assumption \ref{assump:initial_enclosure} with $\Zb = \cl(\inner(\Zb))$, let $N \subseteq \inner(\Zb)$ be a finite set, let the lower extension $\check{N} \subseteq \R^m$ be as in \eqref{eq:lower_extension_initial_enclosure}, and set $U := \maxs{\cl(s(N))}$. Then for each $\bar{u} \in U$ and each index $i \in \{1,\dots,m\}$ there exists a $\bar{z} \in \check{N}$ such that $\bar{z}_i = \bar{u}_i$ and $\bar{z}_{-i} < \bar{u}_{-i}$. In particular, it holds $U \subseteq \check{N} + \R^m_+$.
\end{proposition}

\begin{proof}
By Theorem \ref{thm:existence_generalized_local_upper_bound_set} and Proposition \ref{prop:lower_search_zone_is_nonempty_max}, the set $U \subseteq \Zb$ is a local upper bound set given $N$ w.r.t.\ $\Zb$ and all lower search zones $c(u)$ for $u \in U$ are nonempty. Let $\bar{u} \in U$ and let $i \in \{1,\dots,m\}$. As the lower search zone $c(\bar{u})$ is nonempty, there exists $z' \in c(\bar{u})$. We find $l' \in L'$ and $u' \in U'$ with $l' < z' < \bar{u} \leq u'$. This implies $l' \leq \bar{u} \leq u', l' < \bar{u}$ and $l' < u'$ and thus we have $(l',u') \in \widetilde{L}' \times \widetilde{U}'$ with $l' \leq u'$, where $\widetilde{L}'$ and $\widetilde{U}'$ are as in \eqref{eq:bound_set_initial_enclosure_tilde}. 

First, let $\bar{u}_i = {u}'_i$. We consider the dummy point $\bar{z} := \check{d}^i(l',u') \in \check{N}$. Because $l' < \bar{u}$ holds, this point satisfies
\begin{align}
 \bar{z}_i = \check{d}^i_i(l',u') = u_i' = \bar{u}_i \mbox{ and } \bar{z}_{-i} = \check{d}^i_{-i}(l',u') = l'_{-i} < \bar{u}_{-i}. \label{eq:dummy_point_connect}   
\end{align}

Next, let $\bar{u}_i \neq {u}'_i$. Because $\bar{u} \leq u'$, we have $\bar{u}_i < u_i'$. As the set $N$ is finite, the set $\check{N}$ is nonempty and finite. We find some sufficiently small $\varepsilon > 0$ such that no point $z \in \check{N}$ has its $i$-th component in the interval $(\bar{u}_i,\bar{u}_i+\varepsilon)$ and such that 
\begin{align}
  \hat{u} := (\bar{u}_i + \varepsilon,\bar{u}_{-i}) \in [l',u'] \subseteq \Zb. \notag     
\end{align}
We also have $\hat{u} \in \{ \bar{u} \} + (\R^m_+ \setminus \{ 0 \})$. 
As $\bar{u} \in \maxs{\cl(s(N))}$ we have $\hat{u} \notin \cl(s(N))$. Using $\hat{u} \in \Zb$ and Proposition \ref{proposition:closure_of_lower_search_regions} we get $\hat{u} \notin \cl((N + \R^m_+)^\complement) = (N + \inner(\R^m_+))^\complement$, i.e., $\hat{u} \in N + \inner(\R^m_+)$. This means that there is a point $\bar{z} \in N$ with $\bar{z} < \hat{u}$.   Moreover, we have
$\bar{z} \nless \bar{u}$ because otherwise $\bar{z} \in c(\bar{u}) \subseteq s(N)$ would contradict $s(N) \cap N = \emptyset$. Since $\bar{z} < \hat{u}$ and $\bar{z} \nless \bar{u}$, by the definition of $\hat{u}$ it follows that $\bar{z}_{-i} < \bar{u}_{-i}$ and thus $\bar{z}_i \geq \bar{u}_i$. 
As $\bar{u}_i \leq \bar{z}_{i} < \hat{u}_{i} = \bar{u}_i + \varepsilon$, as $\bar{z} \in N$ and due to the choice of $\varepsilon$ we derive $\bar{z}_i = \bar{u}_i$. Furthermore, we conclude from $\bar{z}_i = \bar{u}_i$ and $\bar{z}_{-i} < \bar{u}_{-i}$ that $\bar{u} \geq \bar{z}$ and thus $U \subseteq \check{N} + \R^m_+$.
\end{proof}

We obtain the nonemptiness and finiteness of the set $\maxs{\cl(s(N))}$: 

\begin{theorem} \label{thm:finiteness_max_generalized_local_upper_bound_set}
Let $\Zb \subseteq \R^m$ be an initial enclosure as in Assumption \ref{assump:initial_enclosure} with $\Zb = \cl(\inner(\Zb))$, let $N \subseteq \inner(\Zb)$ be a finite set, and set $U := \maxs{\cl(s(N))}$. Then the set $U$ is nonempty and finite. 
\end{theorem}

\begin{proof}
By Theorem \ref{thm:existence_generalized_local_upper_bound_set} and Proposition \ref{prop:lower_search_zone_is_nonempty_max}, the set $U \subseteq \Zb$ is a local upper bound set given $N$ w.r.t.\ $\Zb$ such that all lower search zones $c(u)$ for $u \in U$ are nonempty.
As $N \subseteq \inner(\Zb)$ is finite, by Proposition \ref{prop:lower_search_region_is_nonempty} the lower search region $s(N)$ is nonempty and by property (i) of Definition \ref{def:generalized_local_upper_bound_set} the set $U$ is nonempty. 

We show that $U$ is finite by verifying that the set $U$ is contained in a finite set. Let $\check{N} \subseteq \R^m$ be the nonempty and finite lower extension of $N$ as in \eqref{eq:lower_extension_initial_enclosure}. By Proposition \ref{prop:generalized_local_upper_bound_lower_extension_max} for all $\bar{u} \in U$ and 
for all $i \in \{1,\dots,m\}$ we find a point $\bar{z} \in \check{N}$ with $\bar{z}_i = \bar{u}_i$. This implies that 
\begin{align}
    U \subseteq \set{z_1}{z \in \check{N}} \times \set{z_2}{z \in \check{N}} \times \cdots \times \set{z_m}{z \in \check{N}} = \prod\limits_{i = 1}^m \set{z_i}{z \in \check{N}} =: \Pi \notag 
\end{align}
with $| \Pi | \leq | \check{N} |^m < \infty$. 
\end{proof}

Next, we show that local upper bound sets contained in the initial enclosure $\Zb$ with nonempty lower search zones indeed coincide with the set $\maxs{\cl(s(N))}$.

\begin{theorem}
\label{thm:generalized_local_upper_bound_set_unique_max}  Let $\Zb \subseteq \R^m$ be an initial enclosure as in Assumption \ref{assump:initial_enclosure} with $\Zb = \cl(\inner(\Zb))$, let $N \subseteq \inner(\Zb)$ be a finite set, set $U := \maxs{\cl(s(N))}$, and let $U(N) \subseteq \Zb$ be a local upper bound set given $N$ w.r.t.\ $\Zb$ such that the lower search zone $c(u)$ is nonempty for all $u \in U(N)$. Then it holds $U(N) = U$.
\end{theorem}

\begin{proof}
By Theorem \ref{thm:existence_generalized_local_upper_bound_set} and Proposition \ref{prop:lower_search_zone_is_nonempty_max} the set $U \subseteq \Zb$ is a local upper bound set given $N$ w.r.t.\ $\Zb$ such that the lower search zone $c(u)$ is nonempty for all $u \in U$.

First, we show the set inclusion $U(N) \subseteq U$. Let $\bar{u} \in U(N)$. Since $\bar{u} \in U(N) \subseteq \Zb$ satisfies $c(\bar{u}) \neq \emptyset$, by Lemma \ref{lem:closure_of_lower_search_zones} we have $\bar{u} \in \cl(c(\bar{u}))$. It follows, by the finiteness of $U$, with $\cl(c(u)) \subseteq \{ u \} - \R^m_+$ for all $u \in U$ that 
\begin{align}
    \bar{u} \in  \cl(c(\bar{u})) \subseteq \bigcup\limits_{u \in U} \cl(c(u)) \subseteq \bigcup\limits_{u \in U} (\{ u \} - \R^m_+) = U - \R^m_+,
    \label{eq:point_bounded_by_max_set}
\end{align}
and we find some $\bar{u}' \in U$ with $\bar{u} \leq \bar{u}'$.  

Next, we show $\bar{u} = \bar{u}' \in U$ by contradiction. We suppose $\bar{u} \neq \bar{u}'$. 
By Proposition \ref{prop:lower_search_zone_is_nonempty_max} we have $c(\bar{u}') \neq \emptyset$ and by Lemma \ref{lem:closure_of_lower_search_zones} $\bar{u}' \in \cl(c(\bar{u}'))$ and thus there exists $(z^k)_{k \in \N} \subseteq c(\bar{u}')$ with $\lim_{k \rightarrow \infty} z^k = \bar{u}'$. By property (i) of Definition \ref{def:generalized_local_upper_bound_set} and \eqref{eq:point_bounded_by_max_set} we find that for each $k \in \N$ there exist $\hat{u}^k \in U(N)$ and $u^k \in U$ with 
\begin{align}
    z^k < \hat{u}^k \leq u^k. \notag 
\end{align}
Since $U$ is finite, there is a subsequence for which we can assume that $u^k = u' \in U$ is fixed for all $k \in \N$. For simplicity, we denote the subsequences again by $(z^k)_{k \in \N}$, by $(\hat{u}^k)_{k \in \N}$, and by $(u^k)_{k \in \N}$, respectively. We obtain 
\begin{align}
    \bar{u}' = \lim_{k \rightarrow \infty} z^k \leq u' \notag 
\end{align}
and as $\bar{u}',u' \in U$ and by property (ii) of Definition \ref{def:generalized_local_upper_bound_set} we obtain $\bar{u}' = u'$ and thus 
\begin{align}
    z^k < \hat{u}^k \leq u' = \bar{u}' \notag 
\end{align}
for all $k \in  \N$.
Due to $\lim_{k \rightarrow \infty} z^k = \bar{u}'$ this implies $\lim_{k \rightarrow \infty} \hat{u}^k = \bar{u}'$. 
Thereby we have $\hat{u}^k \neq \bar{u}'$ for all $k \in \N$, as otherwise, since $\bar{u} \leq \bar{u}'$ and $\bar{u} \neq \bar{u}'$, for some $\ell \in \N$ we would have for $\bar{u}, \hat{u}^\ell \in U(N)$ that $\bar{u} \leq \hat{u}^\ell$ and $\bar{u} \neq \hat{u}^\ell$, a contradiction to property (ii) of Definition~\ref{def:generalized_local_upper_bound_set}. 

Next, we examine for all $k \in \N$ the index set 
\begin{align}
    I^k :=  \set{ i \in \{1,\dots, m\} }{ \hat{u}^{k}_i = \bar{u}'_i} \notag 
\end{align}
where we have $| I^k | < m$ for all $k \in \N$. As there are just finitely many different index sets, we can again restrict our sequence $(\hat{u}^k)_{k \in \N}$ to one with a fixed index set $I$. Recall that $\hat{u}^k \leq \bar{u}'$ for all $k \in \N$ and thus in particular for $i \notin I$ we have 
\begin{align}
    \hat{u}^1_i < \bar{u}_i'. \notag 
\end{align}
Nevertheless, the sequence $(\hat{u}^k_i)_{k \in \N}$ converges to $\bar{u}'_i$ for all $i \notin I$ and thus, for a sufficiently large $k$ we get $\hat{u}^1_i < \hat{u}^k_i$ for all $i \notin I$. Hence, we have $\hat{u}^1 \in \{ \hat{u}^k \} - (\R^m_+ \setminus \{ 0 \})$ for this sufficiently large $k$ which contradicts property (ii) of Definition \ref{def:generalized_local_upper_bound_set}. Thus, we get $\bar{u} = \bar{u}' \in U$ and we have shown $U(N) \subseteq U$.

Finally, we show that $U \subseteq U(N)$. By Theorem \ref{thm:finiteness_max_generalized_local_upper_bound_set} the set $U$ is finite. Because we have $U(N) \subseteq U$, the set $U(N)$ is finite and so the sets $U$ and $U(N)$ are closed.
As $c(u)$ is nonempty for all $u \in U \cup U(N)$, by Lemma \ref{lem:closure_of_lower_search_zones}, we have $u \in \cl(c(u))$ for all $u \in U \cup U(N)$. We apply Theorem \ref{thm:generalized_local_upper_bound_set_unique} to conclude $U = U(N)$. 
\end{proof}

Using Theorem \ref{thm:generalized_local_upper_bound_set_unique_max} we can even show that for local upper bound sets $U(N) \subseteq \Zb$ the lower search zones $c(u)$ have to be nonempty for all $u \in U(N)$.

\begin{proposition} \label{prop:lower_search_zone_is_nonempty}
Let $\Zb \subseteq \R^m$ be an initial enclosure as in Assumption \ref{assump:initial_enclosure} with $\Zb = \cl(\inner(\Zb))$, let $N \subseteq \inner(\Zb)$ be a finite set, and let $U(N) \subseteq \Zb$ be a local upper bound set given $N$ w.r.t.\ $\Zb$. Then the lower search zone $c(\bar{u})$ is nonempty for all $\bar{u} \in U(N)$. 
\end{proposition}

\begin{proof}
Define the set
\begin{align}
    \widetilde{U} := \set{u \in U(N)}{c(u) \neq \emptyset}. \notag 
\end{align}
According to Proposition \ref{prop:extending_GLUB}, removing all empty search zones ensures that the properties (i) and (ii) of Definition \ref{def:generalized_local_upper_bound_set} are also satisfied for $\widetilde{U}$. Thus, $\widetilde{U}$ is also a local upper bound set and Theorem \ref{thm:generalized_local_upper_bound_set_unique_max} gives $\widetilde{U} = \maxs{\cl(s(N))}$.

Now assume that there exists some $\bar{u} \in U(N) \setminus \widetilde{U}$. Because $\bar{u} \in U(N) \subseteq \Zb$, by Remark \ref{rem:characterization_search_zone_enclosure} we have
\begin{align}
 ( \{ \bar{u} \} - \inner(\R^m_+) ) \cap ( L' + \inner(\R^m_+)) =  c(\bar{u}) = \emptyset. \notag
\end{align}
If $\bar{u} \in L' + \inner(\R^m_+)$, then we find $\bar{l} \in L'$ with $\bar{l} < \bar{u}$ and the point $\bar{u} - 0.5(\bar{u} - \bar{l}) \in c(\bar{u})$  contradicts $c(\bar{u}) = \emptyset$.
Thus, we can assume $\bar{u} \notin L' + \inner(\R^m_+)$. We have $\bar{u} \notin N + \R^m_+$ because this would otherwise, as $N \subseteq L' + \inner(\R^m_+)$, contradict $\bar{u} \notin L' + \inner(\R^m_+)$. 
Hence, by Lemma \ref{lem:obs_for_thm} we get $\bar{u} \in \Zb \setminus (N + \R^m_+) \subseteq \cl(s(N))$. Because $\Zb$ is bounded, the set $\cl(s(N)) \subseteq \Zb$ is compact and thus it satisfies the domination property $\cl(s(N)) \subseteq \maxs{\cl(s(N))} - \R^m_+$. This implies that there exists $u' \in \maxs{\cl(s(N))} = \widetilde{U}$ with $\bar{u} \leq u'$. Due to $\bar{u} \notin \widetilde{U}$, we have $\bar{u} \neq u'$, which contradicts property (ii) of Definition~\ref{def:generalized_local_upper_bound_set} for $U(N)$.
\end{proof}

With the result of Proposition \ref{prop:lower_search_zone_is_nonempty}, we establish by Theorem \ref{thm:generalized_local_upper_bound_set_unique_max} a setting in which all local upper bound sets contained in the initial enclosure $\Zb$ coincide with the set $\maxs{\cl(s(N))}$.

\begin{theorem}
\label{thm:generalized_local_upper_bound_set_unique_max_empty_search_zone}  Let $\Zb \subseteq \R^m$ be an initial enclosure as in Assumption \ref{assump:initial_enclosure} with $\Zb = \cl(\inner(\Zb))$, let $N \subseteq \inner(\Zb)$ be a finite set, set $U := \maxs{\cl(s(N))}$, and let $U(N) \subseteq \Zb$ be a local upper bound set given $N$ w.r.t.\ $\Zb$. Then it holds $U(N) = U$. 
\end{theorem}

\begin{proof}
By Proposition \ref{prop:lower_search_zone_is_nonempty}, we have $c(u) \neq \emptyset$ for all $u \in U(N)$, which implies, by Theorem \ref{thm:generalized_local_upper_bound_set_unique_max}, $U(N) = U$.
\end{proof}

We obtain with Theorem \ref{thm:generalized_local_upper_bound_set_unique_max_empty_search_zone} from Theorem \ref{thm:finiteness_max_generalized_local_upper_bound_set} nonempty and finite local upper bound sets. Note that in  \cite{EichfelderWarnow2023} the finiteness of the local upper bound sets has only been proven for those constructed with an iterative algorithm.

\begin{corollary} \label{cor:finite_generalized_local_upper_bound_set_enclosure}
Let $\Zb \subseteq \R^m$ be an initial enclosure as in Assumption \ref{assump:initial_enclosure} with $\Zb = \cl(\inner(\Zb))$, let $N \subseteq \inner(\Zb)$ be a finite set, and let $U(N) \subseteq \Zb$ be a local upper bound set given $N$ w.r.t.\ $\Zb$. Then the set $U(N)$ is nonempty and finite.
\end{corollary}

Applying Theorem \ref{thm:generalized_local_upper_bound_set_unique_max_empty_search_zone} twice yields local upper bound sets, contained in the initial enclosure $\Zb$, that are unique and coincide with the respective set $\maxs{\cl(s(N))}$.
 
\begin{corollary} \label{cor:unique_generalized_local_upper_bound_set_enclosure}
Let $\Zb \subseteq \R^m$ be an initial enclosure as in Assumption \ref{assump:initial_enclosure} with $\Zb = \cl(\inner(\Zb))$, let $N \subseteq \inner(\Zb)$ be a finite set, and let $U(N), U'(N) \subseteq \Zb$ be two local upper bound sets given $N$ w.r.t.\ $\Zb$. Then it holds $U(N) = \maxs{\cl(s(N))} = U'(N)$.
\end{corollary}

\subsection{Bounds on optimal sets}  \label{sec:approximation_generalized_local_upper_bound_set}

In this section, we discuss how local lower and upper bound sets, as well as the enclosures defined by these sets, can be used to approximate the optimal sets of a given set $S \subseteq \R^m$ in multiobjective optimization. 

To obtain upper bound sets of optimal sets, we will use the following property of the closure operator in the proofs that follow.

\begin{lemma} \label{lem:closure_of_difference_with_interior_of_ordering_cone}
Let $D \subseteq \R^m$ be a set. Then it holds $\cl(D) - \R^m_+ \subseteq \cl(D - \inner(\R^m_+))$. In addition, if $\cl(D)$ is bounded, then it holds $\cl(D - \inner(\R^m_+)) \subseteq \cl(D) - \R^m_+$. 
\end{lemma}

\begin{proof}
First, note that $\cl(D) - \R^m_+ = \cl(D) - \cl(\inner(\R^m_+)) \subseteq \cl(D - \inner(\R^m_+))$. Next, let $\cl(D)$ be bounded. Then $\cl(D)$ is compact and because $\R^m_+$ is closed, we get that $\cl(D) - \R^m_+$ is closed. Thus, we obtain $\cl(D - \inner(\R^m_+)) \subseteq \cl(\cl(D) - \R^m_+) = \cl(D) - \R^m_+$.
\end{proof}

Note that for any compact set $D$ and hence in particular for any finite set $D$, we have $\cl(D) = D$ and this set is bounded. For unbounded local upper bound sets $D$ the set $\cl(D) - \R^m_+$ can be a proper subset of the set $\cl(D - \inner(\R^m_+))$.

First, we show under appropriate assumptions that compact local upper bound sets $U(N)$ serve as upper bound sets of the point set $N$, the minimal set, and the weakly minimal set. Upper bound sets of the point set $N$ are used in multiobjective approximation algorithms such as \cite{EichfelderKirstMengStein2021,LinkVolkwein2023,EichfelderNiebling2019} for enclosures. A related result for the nondominated set, considering both local lower and upper bound sets and more general ordering cones, is given in \cite[Lemma 2.15]{Warnow2026} for finite and stable point sets contained in the interior of an initial enclosure.

\begin{theorem}
\label{thm:generalized_local_upper_bound_set_upper_bound_set}
Let $S \subseteq \R^m$ be a set, let $\Zb \subseteq \R^m$ be a set with $\inner(\Zb) \neq \emptyset$, let $N \subseteq S + \R^m_+$ be a set, and let $U(N) \subseteq \R^m$ be a compact local upper bound set given $N$ w.r.t.\ $\Zb$.
\begin{itemize}
    \item[(a)] Let $N \subseteq \inner(\Zb)$ be stable. Then it holds $N \subseteq U(N) - \R^m_+$.
    \item[(b)] Let $\mins{S} \subseteq \inner(\Zb)$. Then it holds $\mins{S} \subseteq U(N) - \R^m_+$. 
    \item[(c)] Let $\wmins{S} \subseteq \inner(\Zb)$. Then it holds $\wmins{S} \subseteq U(N) - \R^m_+$. 
\end{itemize}
\end{theorem} 

\begin{proof}
We start with showing assertion (c). Let $\bar{z} \in \wmins{S}$. First, we show that $\bar{z} \in \cl(s(S))$. As $\bar{z} \in \wmins{S} \subseteq \inner(\Zb)$, we find some $\bar{\lambda} > 0$ such that $\bar{z} - \lambda e \in \inner(\Zb)$ for all $\lambda \in [0,\bar{\lambda}]$. We set $z^k := \bar{z} - (\bar{\lambda}/k)e$ for all $k \in \N$. We have $z^k \in \inner(\Zb)$ and $z^k < \bar{z}$ for all $k \in \N$ and $\lim_{k \rightarrow \infty} z^k = \bar{z}$. As $\bar{z} \in \wmins{S} \subseteq \wmins{S + \R^m_+}$ and $z^k < \bar{z}$ for all $k \in \N$, we have $z^k \in (S + \R^m_+)^\complement$ for all $k \in \N$. 
Hence, for all $k \in \N$, we have $z^k \in (S + \R^m_+)^\complement \cap \inner(\Zb) = s(S)$. It follows that $\bar{z} \in \cl(s(S))$.
As $N \subseteq S + \R^m_+$, we get $N + \R^m_+ \subseteq S + \R^m_+$ and $(S + \R^m_+)^\complement \subseteq (N + \R^m_+)^\complement$. 
We obtain $\bar{z} \in \cl(s(S)) = \cl((S + \R^m_+)^\complement \cap \inner(\Zb)) \subseteq \cl((N + \R^m_+)^\complement \cap \inner(\Zb)) = \cl(s(N))$. 
Because $U(N)$ is a compact local upper bound set, we have $\cl(U(N)) = U(N)$ and it follows with Lemma \ref{lem:closure_of_difference_with_interior_of_ordering_cone} that  
\begin{align}
 \bar{z} \in \cl(s(N)) = \cl( \bigcup\limits_{u \in U(N)} c(u)) \subseteq \cl(U(N) - \inner(\R^m_+)) = U(N) - \R^m_+. \notag       
\end{align}
The other claims follow in a similar way where for statement (a) we use the stability of the set $N$ and for statement (b) we use the minimality property and $\mins{S} = \mins{S + \R^m_+}$.
\end{proof}

In \cite{EichfelderKirstMengStein2021} the nondominated set is approximated by enclosures $E(L,U(N))$ using finite local upper bound sets with the initial sets being boxes. In \cite{EichfelderStein2024} it is discussed that in  \cite{EichfelderKirstMengStein2021} the constructed enclosure covers the set $B \cap \Zb$, the boundary of the upper image $B := \bd(S + \R^m_+)$ of an image set $S$ intersected with the initial box $\Zb$. Therefore, in \cite{EichfelderStein2024} it is suggested to project the lower bound set $L$ of the enclosure into the initial box $\Zb$. Such projection steps may tighten the approximation, but they can also be computationally expensive. For this reason, we extend \cite[Lemma 3.2]{EichfelderStein2024} to cover the set $B \cap \Zb$ for the initial set being an enclosure $\Zb$ by a compact local upper bound set $U(N)$ and we relax some of the assumptions made in \cite{EichfelderStein2024}.
Moreover, we only need $\wmins{S} \subseteq \Zb$ instead of $\wmins{S} \subseteq \inner(\Zb)$ at the price of the additional assumptions that the set $S$ is compact and that $\Zb \subseteq \R^m$ is an initial enclosure with $\Zb = \cl(\inner(\Zb))$ and $\mins{S} \subseteq \inner(\Zb)$.

\begin{theorem} \label{thm:boundary_in_generalized_local_upper_bound_set}
Let $S \subseteq \R^m$ be a compact set, set $B := \bd(S + \R^m_+)$, let $\Zb \subseteq \R^m$ be an initial enclosure as in Assumption \ref{assump:initial_enclosure} with $\Zb = \cl(\inner(\Zb))$ and $\mins{S} \subseteq \inner(\Zb)$, let $N \subseteq S + \R^m_+$ be a set, and let $U(N) \subseteq \R^m$ be a compact local upper bound set given $N$ w.r.t.\ $\Zb$.
\begin{itemize}
\item[(a)] Then it holds $B \cap \Zb \subseteq U(N) - \R^m_+$ and $\mins{S} \subseteq U(N) - \R^m_+$.
\item[(b)] Let $\wmins{S} \subseteq \Zb$. Then it holds $\wmins{S} \subseteq U(N) - \R^m_+$.
\end{itemize}
\end{theorem}

\begin{proof}
First, we show part (a). Because $B = \cl(S + \R^m_+) \cap \cl((S + \R^m_+)^\complement)\subseteq \cl((S + \R^m_+)^\complement)$, it follows that 
\begin{align}
    B \cap \Zb \subseteq \cl((S + \R^m_+)^\complement) \cap \Zb. \label{eq:inclusion1}
\end{align}
Since the set $S$ is compact, we get 
\begin{align}
    S + \R^m_+ = \mins{S} + \R^m_+. \label{eq:upper_image_domination}
\end{align} 
It follows that 
\begin{align}
    \cl((S + \R^m_+)^\complement) \cap \Zb = \cl((\mins{S} + \R^m_+)^\complement) \cap \Zb. \label{eq:inclusion2}
\end{align}
We have $\mins{S} \subseteq \inner(\Zb) \subseteq L' + \inner(\R^m_+)$. Because the set $S$ is compact, the set $S + \R^m_+$ is closed. 
This implies by \eqref{eq:upper_image_domination} that $\mins{S}$ is $\R^m_+$-closed. Because the initial enclosure $\Zb \subseteq \R^m$ is as in Assumption \ref{assump:initial_enclosure} and satisfies $\Zb = \cl(\inner(\Zb))$ and because $\mins{S} \subseteq L' + \inner(\R^m_+)$ is an $\R^m_+$-closed set, by Proposition \ref{proposition:closure_of_lower_search_regions} we get
\begin{align}
   \cl((\mins{S} + \R^m_+)^\complement) \cap \Zb = \cl(s(\mins{S})). \label{eq:inclusion3}
\end{align}
Again, by \eqref{eq:upper_image_domination}, we obtain 
\begin{align}
    \cl(s(\mins{S})) = \cl(s(S)). \label{eq:inclusion4} 
\end{align}
As $N \subseteq S + \R^m_+$, we have $N + \R^m_+ \subseteq S + \R^m_+$. It follows that $s(S) \subseteq (N + \R^m_+)^\complement \cap \inner(\Zb) = s(N)$ and hence 
\begin{align}
  \cl(s(S)) \subseteq \cl(s(N)). \label{eq:inclusion5}   
\end{align}
Because $U(N)$ is a compact local upper bound set, we have $\cl(U(N)) = U(N)$ and we conclude with Lemma \ref{lem:closure_of_difference_with_interior_of_ordering_cone} that  
\begin{align}
 \cl(s(N)) = \cl \left( \bigcup\limits_{u \in U(N)} c(u) \right) \subseteq \cl(U(N) - \inner(\R^m_+)) = U(N) - \R^m_+. \label{eq:inclusion6}       
\end{align}
With \eqref{eq:inclusion1}, \eqref{eq:inclusion2}, \eqref{eq:inclusion3}, \eqref{eq:inclusion4}, \eqref{eq:inclusion5} and \eqref{eq:inclusion6}, we obtain 
\begin{align}
    B \cap \Zb \subseteq U(N) - \R^m_+. \label{eq:inclusion7}
\end{align}
Moreover, as $\mins{S} \subseteq \Zb$ and $\mins{S} \subseteq B$, it follows from \eqref{eq:inclusion7} that $\mins{S} \subseteq U(N) - \R^m_+$.

Next, we verify claim (b). As $\wmins{S} \subseteq \Zb$ and $\wmins{S} \subseteq B$, it follows from claim (a) that $\wmins{S} \subseteq B \cap \Zb \subseteq U(N) - \R^m_+$.
\end{proof}

Next, we show that, under appropriate assumptions, the enclosures $E(L,U(N))$ defined by compact local upper bound sets $U(N)$ contain the set $N$, the set $\mins{S}$, the set $\wmins{S}$, and the set $B \cap \Zb$ for the initial set $\Zb$ being an enclosure and thus can be used in a numerical algorithm to approximate these sets. The lower bound set $L$ of such an enclosure depends on the underlying algorithmic framework; see, for example, \cite{EichfelderKirstMengStein2021}.
Furthermore, we provide a sufficient condition for the assumption $B \cap \Zb \subseteq E(L, U(N)) \subseteq \Zb$ from \cite[Proposition 3.27, Proposition 3.28]{EichfelderHoff2026a}. This assumption is required in the convergence analysis of approximation algorithms because it appears in the assumptions for a triangle inequality-like relation of the width of an enclosure as a quality measure.

\begin{theorem} \label{thm:boundary_in_genearlized_enclosure_initial_enclosure}
Let $S \subseteq \R^m$ be a compact set, set $B := \bd(S + \R^m_+)$, let $\Zb \subseteq \R^m$ be an initial enclosure as in Assumption \ref{assump:initial_enclosure} with $\Zb = \cl(\inner(\Zb))$ and $\mins{S} \subseteq \inner(\Zb)$, let $L \subseteq \R^m$ be a set with $\mins{S} \subseteq L + \R^m_+$, let $N \subseteq S + \R^m_+$ be a set, and let $U(N) \subseteq \R^m$ be a compact local upper bound set given $N$ w.r.t.\ $\Zb$. 
\begin{itemize}
\item[(a)] Let $N \subseteq \inner(\Zb)$ be stable. Then it holds $N \subseteq E(L, U(N))$.
\item[(b)] Then it holds $B \cap \Zb \subseteq E(L, U(N))$ and $\mins{S} \subseteq E(L,U(N))$. 
\item[(c)] Let $\wmins{S} \subseteq \Zb$. Then it holds $\wmins{S} \subseteq E(L, U(N))$. 
\item[(d)] Let $L \subseteq L' + \R^m_+$ and $U(N) \subseteq U' - \R^m_+$. Then it holds $B \cap \Zb \subseteq E(L, U(N)) \subseteq \Zb$.
\end{itemize}
\end{theorem} 

\begin{proof}
First, we show assertions (a), (b), and (c). By Theorem \ref{thm:generalized_local_upper_bound_set_upper_bound_set} and Theorem \ref{thm:boundary_in_generalized_local_upper_bound_set}, we get $N, B \cap \Zb, \mins{S}, \wmins{S} \subseteq U(N) - \R^m_+$, respectively. 
Because $S$ is compact, we have $S \subseteq \mins{S} + \R^m_+$ and $B \cap \Zb \subseteq B \subseteq S + \R^m_+$. It follows that $N, B \cap \Zb, \mins{S}, \wmins{S} \subseteq S + \R^m_+ \subseteq \mins{S} + \R^m_+ \subseteq L + \R^m_+$. This implies $N, B \cap \Zb, \mins{S}, \wmins{S} \subseteq E(L,U(N))$, respectively.

For showing claim (d), note that since $L \subseteq L' + \R^m_+$ and $U(N) \subseteq U' - \R^m_+$, we get 
$E(L,U(N)) = (L + \R^m_+) \cap (U(N) - \R^m_+) \subseteq  (L' + \R^m_+) \cap (U' - \R^m_+) = E(L',U') = \Zb$. Assertion (b) yields $B \cap \Zb \subseteq E(L,U(N)) \subseteq \Zb$. 
\end{proof} 

We show that local lower bound sets, according to Definition \ref{def:generalized_local_lower_bound_set}, serve under appropriate assumptions as lower bound sets of the minimal set. For finite local lower bound sets w.r.t.\ finite point sets and the initial sets being enclosures or boxes, a similar result was obtained in \cite[Lemma 4.7]{EichfelderWarnow2023} and \cite[Remark 3.12]{Warnow2023} or \cite{EichfelderHoff2026c}, respectively. 
We provide the general result here to facilitate the application of Theorem \ref{thm:boundary_in_genearlized_enclosure_initial_enclosure}. We include its proof since the result cannot be obtained directly from 
Theorem \ref{thm:generalized_local_upper_bound_set_upper_bound_set} for local upper bound sets.

\begin{theorem} \label{thm:generalized_local_lower_bound_set_lower_bound_set}
Let $S \subseteq \R^m$ be a set, let $\Zb \subseteq \R^m$ be a set with $\inner(\Zb) \neq \emptyset$ and $\mins{S} \subseteq \inner(\Zb)$, let $M \subseteq (S + \inner(\R^m_+))^\complement$ be a set, and let $L(M) \subseteq \R^m$ be a compact local lower bound set given $M$ w.r.t.\ $\Zb$. Then it holds $\mins{S} \subseteq L(M)+\R^m_+$.
\end{theorem} 

\begin{proof}
Let $\bar{z} \in \mins{S} \subseteq \inner(\Zb)$. 
First, we show that $\bar{z} \in \cl(S(M))$. 
Because $\bar{z} \in \mins{S} \subseteq \inner(\Zb)$ holds, we find a $\bar{\lambda} > 0$ such that $\bar{z} + \lambda e \in \inner(\Zb)$ for all $\lambda \in [0,\bar{\lambda}]$. We set $z^k := \bar{z} + (\bar{\lambda}/k)e$ for all $k \in \N$. We have $z^k \in \inner(\Zb)$ for all $k \in \N$ and $\lim_{k \rightarrow \infty} z^k = \bar{z}$.
Moreover, for all $k \in \N$ we get $z^k \in S + \inner(\R^m_+)$. We show 
\begin{align}
  S + \inner(\R^m_+) \subseteq (M - \R^m_+)^\complement  \label{eq:containment_set_minus_cone} 
\end{align}
by contradiction. Suppose that there exists some $z \in (S + \inner(\R^m_+)) \cap (M - \R^m_+)$.  
Then there exist $z' \in M$ and $d \in \R^m_+$ with $z = z' - d$. Thus, $z' = z + d \in S + \inner(\R^m_+) + \R^m_+ = S + \inner(\R^m_+)$, contradicting $M \subseteq (S + \inner(\R^m_+))^\complement$.  
Hence, \eqref{eq:containment_set_minus_cone} holds and for all $k \in \N$ we have 
\begin{align}
  z^k \in (S + \inner(\R^m_+)) \cap \inner(\Zb) \subseteq (M - \R^m_+)^\complement \cap \inner(\Zb) = S(M). \notag  
\end{align}
It follows that $\bar{z} \in \cl(S(M))$. As $L(M)$ is compact, the set $L(M) + \R^m_+$ is closed and we obtain  
\begin{align}
\begin{array}{rclclcl}
  \bar{z} \in \cl(S(M)) & = & \cl \left( \bigcup\limits_{l \in L(M)} C(l) \right) & \subseteq & \cl(L(M) + \inner(\R^m_+)) \\
     & \subseteq &  \cl(L(M) + \R^m_+) & = & L(M) + \R^m_+.
\end{array}
     \notag       
\end{align}
\end{proof}    

\subsection{Iterative updates and order independence}
\label{sec:specific_generalized_local_upper_bound_sets}

Since local upper bound sets need not be finite or unique in general (see Example \ref{ex:generalized_local_upper_bound_set_search_zone}), we focus in this section on iteratively computed local lower and upper bound sets. 
We recall the algorithms from \cite{EichfelderWarnow2023,Warnow2023}, investigate the position of the resulting sets and show that the result is independent of the order of the updates. These properties are relevant for convergence proofs of uniquely defined approximation algorithms. To understand these properties, it is important to keep in mind the respective algorithms. For this reason, we recall Algorithm \ref{alg:LUBupdate} from \cite{EichfelderWarnow2023,Warnow2023} 
\begin{algorithm}[ht]
\caption{Updating a local upper bound set} \label{alg:LUBupdate}
\textbf{Input: } Nonempty, finite local upper bound set $U_{a}(D)$ given $D$ w.r.t.\ $\Zb$ and point $\bar{z} \in \R^m$ \\
\textbf{Output: } Updated local upper bound set $U_{a}(D \cup \{ \bar{z} \})$
\begin{algorithmic}[1] 
\State \textbf{procedure} UpdateLUB($U_{a}(D)$,$\bar{z}$)
\State $A = \set{u \in U_{a}(D)}{\bar{z} < u}$               \label{st:GLUB_A}
\For{$i \in \{1,\dots,m\}$} 
\State $B_i = \set{u \in U_{a}(D)}{\bar{z}_i = u_i \mbox{ and } \bar{z}_{-i} < u_{-i}}$ \State  $R_i = \emptyset$ \;                                         \label{st:GLUB_B}
\EndFor
\For{$i \in \{1,\dots,m\}$} 
\label{st:GLUB_forR_start}
\For{$u \in A$}                                        \label{st:GLUB_forlp2_start}
\State $R_i = R_i \cup \{ (\bar{z}_i,u_{-i}) \}$              \label{st:GLUB_candidate}
\EndFor                                                 \label{st:GLUB_forlp2_end}
\EndFor \label{st:GLUB_forR_end}
\For{$ i \in \{1,\dots,m\}$} \label{st:GLUB_forP_start}
\State $P_i = \set{u \in R_i}{u \nleq u' \mbox{ for all } u' \in R_i \cup B_i, u' \neq u}$ \;                                                  \label{st:GLUB_filtering}
\EndFor \label{st:GLUB_forP_end}
\State $U_{a}(D \cup \{ \bar{z} \}) = (U_{a}(D) \setminus A) \cup (\bigcup_{i \in \{1,\dots,m\}} P_i)$ \label{st:GLUB_updateGLUB}
\State \textbf{end procedure}
\end{algorithmic} 
\end{algorithm}
to iteratively compute a local upper bound set $U_a(N)$ given a finite point set $N \subseteq \R^m$ w.r.t.\ an initial enclosure $\Zb$ as in Assumption~\ref{assump:initial_enclosure} and Algorithm \ref{alg:LLBupdate} from \cite{EichfelderWarnow2023,Warnow2023} 
\begin{algorithm}[ht]
\caption{Updating a local lower bound set} \label{alg:LLBupdate}
\textbf{Input: } Nonempty, finite local lower bound set $L_{a}(D)$ given $D$ w.r.t.\ $\Zb$ and point $\bar{z} \in \R^m$ \\
\textbf{Output: } Updated local lower bound set $L_{a}(D \cup \{ \bar{z} \})$
\begin{algorithmic}[1] 
\State \textbf{procedure} UpdateLLB($L_{a}(D)$,$\bar{z}$)
\State $A = \set{l \in L_{a}(D)}{\bar{z} > l}$               
\For{$i \in \{1,\dots,m\}$} 
\State $B_i = \set{l \in L_{a}(D)}{\bar{z}_i = l_i \mbox{ and } \bar{z}_{-i} > l_{-i}}$ 
\State  $R_i = \emptyset$ \;                                  
\EndFor
\For{ $i \in \{1,\dots,m\}$} 
\For{ $l \in A$}                                        
\State $R_i = R_i \cup \{ (\bar{z}_i,l_{-i}) \}$              
\EndFor                                                 
\EndFor
\For{$i \in \{1,\dots,m\}$} 
\State $P_i = \set{l \in R_i}{l \ngeq l' \mbox{ for all } l' \in R_i \cup B_i, l' \neq l}$ \;                                           
\EndFor
\State $L_{a}(D \cup \{ \bar{z} \}) = (L_{a}(D) \setminus A) \cup (\bigcup_{i \in \{1,\dots,m\}} P_i)$ 
\State \textbf{end procedure}
\end{algorithmic} 
\end{algorithm}
to iteratively determine a local lower bound set $L_a(M)$ given a finite set $M \subseteq \R^m$ w.r.t.\ an initial enclosure $\Zb \subseteq \R^m$ as in Assumption \ref{assump:initial_enclosure}.
Based on \cite{EichfelderHoff2026c,EichfelderWarnow2022, EichfelderWarnow2023,
KlamrothLacourVanderpooten2015,Warnow2023}, each application of Algorithm \ref{alg:LUBupdate} starts for some point set $D \subseteq N$ with a nonempty, finite local upper bound set $U_a(D)$ and a point $\bar{z} \in N \setminus D$.
Algorithm \ref{alg:LUBupdate} saves in the set $A := \set{u \in U_{a}(D)}{\bar{z} < u}$ all local upper bounds that are strictly dominated by the point $\bar{z}$ and in the sets $B_i = \set{u \in U_{a}(D)}{\bar{z}_i = u_i \mbox{ and } \bar{z}_{-i} < u_{-i}}$ for $i \in \{1,\dots,m \}$ the local upper bounds that coincide with $\bar{z}$ in the $i$-th component and are strictly larger than $\bar{z}$ in all other components. The sets $R_i := \bigcup_{u \in A} \{ (\bar{z}_i, u_{-i}) \}$ for $i \in \{1,\dots,m\}$
contain the candidates for the updated local upper bound set that are computed by projections. Redundant candidates are eliminated by a filtering step and the sets $P_i := \set{u \in R_i}{u \nleq u' \mbox{ for all } u' \in R_i \cup B_i, u' \neq u}$  for $i \in \{1,\dots,m\}$ store the remaining candidates. Note that we have
\begin{align}
    P_i = \maxs{R_i \cup B_i} \cap R_i \notag 
\end{align}
for all $i \in \{1,\dots,m\}$. The updated local upper bound set $U_{a}(D \cup \{ \bar z \}) := (U_{a}(D) \setminus A) \cup (\bigcup_{i \in \{1,\dots,m\}} P_i)$  consists of all local upper bounds that are not strictly dominated by the given point $\bar{z}$ and the remaining candidates. 
We start with the local upper bound set $U_{a}(\emptyset)  = U'$ and apply Algorithm \ref{alg:LUBupdate} iteratively to the points of the finite set $N$ in any previously defined order to obtain a nonempty, finite local upper bound set $U_a(N)$ given the finite point set $N$ and the initial enclosure $\Zb$. To keep this circumstance in mind, we label these sets $U_{a}(D)$, for $D \subseteq N$, by an index $a$ that stands for Algorithm. 
Similarly, we define the notation for Algorithm \ref{alg:LLBupdate} and obtain a nonempty, finite local lower bound set $L_{a}(M) \subseteq \R^m$ given $M$ w.r.t.\ $\Zb$ starting with $L_{a}(\emptyset)  = L'$ and applying Algorithm \ref{alg:LLBupdate} iteratively on the points of $M \subseteq \R^m$ in any predefined order.
We refer to \cite{EichfelderHoff2026c,
EichfelderWarnow2022, EichfelderWarnow2023, KlamrothLacourVanderpooten2015, Warnow2023} for a more detailed explanation of Algorithm \ref{alg:LUBupdate} and Algorithm \ref{alg:LLBupdate} as well as some examples.

Although the correctness of Algorithm \ref{alg:LUBupdate} has already been established in \cite{EichfelderWarnow2022,EichfelderWarnow2023,KlamrothLacourVanderpooten2015,Warnow2023} under various assumptions, we provide a self-contained proof in our general setting as a basis for the subsequent analysis of iteratively computed local upper bound sets.
Moreover, we derive a tighter cardinality bound for each update than the one given in \cite{EichfelderWarnow2023}.
In addition, we prove the nonemptiness of the iteratively computed local upper bound sets. 

\begin{theorem} \label{thm:generalized_LUB_algorithm_correct}
Let $\Zb \subseteq \R^m$ be an initial enclosure as in Assumption \ref{assump:initial_enclosure} and let $N \subseteq \R^m$ be a finite set. Then starting with $U_{a}(\emptyset)  = U'$ and applying Algorithm \ref{alg:LUBupdate} iteratively on the points of $N$ returns a nonempty and finite local upper bound set $U_{a}(N) \subseteq \R^m$ given $N$ w.r.t.\ $\Zb$. 
\end{theorem}

\begin{proof}
We prove the claim by induction. At the beginning, the set $U'$ is a nonempty, finite and stable set and we have 
$s(\emptyset) = \inner(\Zb) = (L' + \inner(\R^m_+)) \cap (U' - \inner(\R^m_+)) = \bigcup_{u \in U'} c(u)$. The set $U_{a}(\emptyset) = U'$ is a nonempty, finite local upper bound set given $\emptyset$ w.r.t.\ $\Zb$. 

Next, let $D \subseteq N$ be a finite set and let $U_{a}(D)$ be a nonempty, finite local upper bound set given $D$ w.r.t.\ $\Zb$ obtained by starting with $U_{a}(\emptyset)  = U'$ and applying Algorithm \ref{alg:LUBupdate} iteratively on the points of $D$ in any order. Let $\bar z \in N \setminus D$. We prove that the set $U_{a}(D \cup \{ \bar z \})$ is a nonempty, finite local upper bound set given the set $D \cup \{ \bar z\}$ w.r.t.\ the initial enclosure $\Zb$. 

First, we verify that the set $U_{a}(D \cup \{ \bar z \})$ satisfies property (i) of Definition \ref{def:generalized_local_upper_bound_set}, that is, $s(D \cup \{ \bar z \}) = \bigcup_{v \in U_{a}(D \cup \{ \bar{z} \}) } c(v)$. The updated lower search region can be written as
\begin{align}
    \begin{array}{rclcl}
        s(D \cup \{ \bar z \}) 
    & = & s(D) \setminus (\{ \bar{z} \} + \R^m_+) & = & \bigcup\limits_{u \in U_{a}(D)} ( c(u) \setminus (\{ \bar{z} \} + \R^m_+)) 
    \end{array} \notag 
\end{align} 
because $U_{a}(D)$ is a local upper bound set given $D$ w.r.t.\ $\Zb$. 
By the definition of $A$ in Algorithm \ref{alg:LUBupdate}, for every $u \in U_a(D) \setminus A$ there is no $z \in c(u)$ with $z \in \{ \bar{z} \} + \R^m_+$, since otherwise $\bar{z} \leq z < u$, a contradiction to $u \notin A$. Hence, for all $u \in U_a(D) \setminus A$, we have 
\begin{align}
  c(u) \setminus (\{ \bar{z} \} + \R^m_+) = c(u). \notag
\end{align}
For the points $u \in A$, we obtain from \cite[Lemma 4.4]{EichfelderWarnow2023} 
\begin{align}
    c(u) \setminus (\{ \bar{z} \} + \R^m_+) = \bigcup_{i \in \{1,\dots,m\}} c((\bar{z}_i, u_{-i})). \notag 
\end{align}
Combining both cases yields 
\begin{align}
        s(D \cup \{ \bar z \}) 
    = \left( \bigcup\limits_{u \in U_{a}(D) \setminus A} c(u) \right) \cup \left( \bigcup\limits_{i \in \{1,\dots,m\}} \bigcup\limits_{v \in R_i} c(v) \right) =: W \notag
\end{align} 
with $R_i, i \in \{1,\dots,m\}$ the sets in Algorithm \ref{alg:LUBupdate} at the end of the loop of lines \ref{st:GLUB_forR_start} -- \ref{st:GLUB_forR_end}. 
For showing property (i) of Definition \ref{def:generalized_local_upper_bound_set} we show $W = W'$, where 
\begin{align}
     W' := \bigcup_{v \in U_{a}(D \cup \{ \bar{z} \}) } c(v) \notag 
\end{align}
is built using the set $U_{a}(D \cup \{ \bar{z} \})$ as defined in line \ref{st:GLUB_updateGLUB} of Algorithm \ref{alg:LUBupdate}, i.e., after filtering the points in $R_i$ for every $i \in \{1,\dots,m\}$. For  seeing the set inclusion $W' \subseteq W$, note that $A \subseteq U_a(D)$, 
\begin{align}
    W' = \left( \bigcup\limits_{u \in U_a(D) \setminus A} c(u) \right) \cup \left( \bigcup\limits_{i = 1}^m \bigcup\limits_{v \in P_i} c(v) \right) \notag
\end{align}
and $P_i \subseteq R_i$ for all $i \in \{1,\dots,m\}$, where $P_i, i \in \{1,\dots,m\}$, are the sets in Algorithm \ref{alg:LUBupdate} at the end of the loop of lines \ref{st:GLUB_forP_start} -- \ref{st:GLUB_forP_end}.

For showing the set inclusion $W \subseteq W'$, by noting that $P_i \subseteq R_i$ for all $i \in \{1,\dots,m\}$, we only need to show that for any $i \in \{1,\dots,m\}$ and any $v \in R_i$, we have $c(v) \subseteq W'$. Thus, let now $v \in R_i$ for some $i \in \{1,\dots,m\}$. The set $R_i \cup B_i$ is finite and by the domination property there exists $v' \in \maxs{R_i \cup B_i}$ with $v \leq v'$. Recall that $P_i = \maxs{R_i \cup B_i} \cap R_i$, and thus by the definition of $B_i$, 
\begin{align}
    \maxs{R_i \cup B_i} \subseteq P_i \cup B_i \subseteq P_i \cup (U_a(D) \setminus A) \subseteq U_a(D \cup \{ \bar{z} \}). \notag 
\end{align}
Hence, $v' \in U_a(D \cup \{ \bar{z} \})$ and we get $c(v) \subseteq c(v') \subseteq W'$. This proves $W \subseteq W'$ and thus property (i) of Definition \ref{def:generalized_local_upper_bound_set}. 

Next, we verify that the set $U_{a}(D \cup \{ \bar z \})$ satisfies property (ii) of Definition \ref{def:generalized_local_upper_bound_set}  by contradiction. 
\begin{align}
    \mbox{ Let } v^1, v^2 \in U_{a}(D \cup \{ \bar z \}) \mbox{ with } v^1 \leq v^2 \mbox{ and } v^1 \neq v^2. \notag 
\end{align}

First, let $v^1, v^2 \in U_{a}(D) \setminus A$. Then we obtain a contradiction because $U_{a}(D)$ is a local upper bound set. 

Second, let $v^1 \in U_{a}(D) \setminus A$ and let $v^2 \in P_i$ for some $i \in \{1,\dots,m\}$.  As $v^2 \in P_i$, there exists some $u^2 \in A \subseteq U_{a}(D)$ such that $v^2 = (\bar z_i, u^2_{-i}) \leq u^2$. As $u^2 \in A$ and $v^1 \notin A$, we have $v^1 \neq u^2$ and $v^1 \leq v^2 \leq u^2$, which contradicts the stability of $U_a(D)$.

Third, let $v^1 \in P_i$ for some $i \in \{1,\dots,m\}$ and let $v^2 \in U_{a}(D) \setminus A$. As $v^1 \in P_i$, there exists $u^1 \in A$ such that $v^1 = (\bar z_i, u^1_{-i})$. Because $u^1 \in A$, we have $\bar{z} < u^1$. We get $\bar{z}_i = v^1_i \leq v^2_i$ and $\bar{z}_{-i} < u^1_{-i} = v^1_{-i} \leq v^2_{-i}$. Since $v^2 \notin A$, we have $\bar{z} \nless v^2$, i.e., $\bar{z}_i = v^2_i$. Thus $v^2 \in B_i$. Because $v^1 \leq v^2$ and $v^1 \neq v^2$, this contradicts $v^1 \in P_i$.

Fourth, let $v^1 \in P_i$ and $v^2 \in P_k$ for some $i,k \in \{1,\dots,m\}$. We have $i \neq k$ as otherwise $v^1, v^2 \in R_i, v^1 \neq v^2$ and $v^1 \leq v^2$ contradict $v^1 \in P_i$. By the definition of $R_k$ and $R_i$, there are $u^1, u^2 \in A$ such that $v^1 = (\Bar{z}_{i}, u^1_{-i})$ and $v^2 = (\Bar{z}_{k}, u^2_{-k})$. Due to $k \neq i$, we have $v^2_k = \bar{z}_k < u^1_k = v^1_k$, which contradicts $v^1 \leq v^2$. 

Moreover, to prove nonemptiness, we need to show $U_a(D \cup \{ \bar{z} \}) \neq \emptyset$.  By step~\ref{st:GLUB_updateGLUB} of Algorithm \ref{alg:LUBupdate}, we have 
\begin{align}
    U_{a}(D \cup \{ \bar z \}) := (U_{a}(D) \setminus A) \cup (\bigcup_{i \in \{1,\dots,m\}} P_i). \label{eq:updateGLUB} 
\end{align}
First, we assume $A \subsetneq U_a(D)$. Then $U_a(D) \setminus A \neq \emptyset$ and we are done.
Otherwise we have $A = U_a(D)$. Then $B_i = \emptyset$ for all $i \in \{1,\dots,m\}$. As $A$ is finite, the sets $R_i, i \in \{1,\dots,m\}$ are finite and nonempty. For all $i \in \{1,\dots,m\}$, we have 
\begin{align}
    P_i = \maxs{R_i \cup B_i} \cap R_i = \maxs{R_i}, \notag 
\end{align}
which is a nonempty, finite set. By \eqref{eq:updateGLUB} the set $U_{a}(D \cup \{ \bar z \})$ is nonempty. 

Furthermore, we verify that the set $U_a(D \cup \{ \bar z \})$ is finite. During the execution of Algorithm \ref{alg:LUBupdate} for $U_{a}(D)$ and $\bar z$ we have $|A| \leq |U_{a}(D)|$ as well as $|P_i| \leq |R_i| \leq |A|$ for all $i \in \{1,\dots,m\}$. 
Thus, the size of the local upper bound set after applying Algorithm \ref{alg:LUBupdate} for $U_{a}(D)$ and $\bar z$ is bounded by 
\begin{align}
    \begin{array}{rclcl}
    | U_a(D \cup \{ \bar{z} \}) | & = & | (U_a(D) \setminus A) \cup (\bigcup\limits_{i \in \{1,\dots,m\}} P_i) | & \leq & | U_a(D) | - | A | + \sum\limits_{i = 1}^m | P_i | \\
    & \leq & | U_a(D) | + (m - 1) | A | & \leq & m \ | U_a(D) |.
    \end{array} \notag    
\end{align}

Hence, by induction, the set $U_{a}(N)$ is a nonempty, finite local upper bound set given $N$ w.r.t.\ $\Zb$.
\end{proof}

Note that in Theorem \ref{thm:generalized_LUB_algorithm_correct} we do not assume $N \subseteq \inner(\Zb)$, $\Zb = \cl(\inner(\Zb))$ and $U_a(N) \subseteq \Zb$. 
Consequently, some iteratively computed local upper bound set can induce empty lower search zones (see Proposition \ref{prop:lower_search_zone_is_nonempty}) and $U_a(N) = \maxs{\cl(s(N))}$ does not need to hold (see Theorem \ref{thm:generalized_local_upper_bound_set_unique_max_empty_search_zone}).

Next, we give some properties of iteratively computed local lower and upper bound sets that are useful for convergence estimations in approximation algorithms. First, we show that iteratively constructed local upper bound sets are in some sense monotone w.r.t.\ their point set. For example, in \cite{EichfelderWarnow2022,EichfelderWarnow2023,Warnow2023} this property ensures that the approximations do not become worse during the execution of the respective enclosure algorithm. 

\begin{proposition}
\label{prop:generalized_local_upper_bound_set_upper_bound_set}
Let $\Zb \subseteq \R^m$ be an initial enclosure as in Assumption \ref{assump:initial_enclosure}, let $D \subseteq \R^m$ be a finite set, let $U_{a}(D) \subseteq \R^m$ be a local upper bound set given $D$ w.r.t.\ $\Zb$ obtained by initializing $U_{a}(\emptyset)  = U'$ and applying Algorithm \ref{alg:LUBupdate} iteratively on the points of $D$, and let $\bar z \in \R^m$. Then it holds $U_{a}(D \cup \{ \bar z \}) \subseteq U_{a}(D) - \R^m_+$.
\end{proposition}

\begin{proof}  
The assertion follows from \cite[Corollary 3.15]{Warnow2023}.
\end{proof}    

Second, iteratively computed local upper bound sets are not necessarily contained in the initial enclosure, but the bounding set $U'$ still remains an upper bound set of them. However, we also present conditions under which the iteratively computed local upper bound sets are contained in the initial enclosure. Furthermore, iteratively computed local upper bound sets lie in the upper image of a set provided that the point set and the upper bound set of the initial enclosure are in the upper image of this set. The containment property of the point set also appears in the assumptions of the approximation results Theorem \ref{thm:generalized_local_upper_bound_set_upper_bound_set}, 
Theorem \ref{thm:boundary_in_generalized_local_upper_bound_set} and Theorem \ref{thm:boundary_in_genearlized_enclosure_initial_enclosure}.
The containment property for the bounding set is important, for example, for \cite[Proposition 3.27, Proposition 3.28]{EichfelderHoff2026a}, which provide a triangular-inequality-like relation for the width of an enclosure as a quality measure.  

\begin{proposition} \label{prop:generalized_local_upper_bound_set_upper_bound_initial}
Let $\Zb \subseteq \R^m$ be an initial enclosure as in Assumption \ref{assump:initial_enclosure}, let $N \subseteq \R^m$ be a finite set, and let $U_{a}(N) \subseteq \R^m$ be a local upper bound set given $N$ w.r.t.\ $\Zb$ obtained by initializing $U_{a}(\emptyset)  = U'$ and applying Algorithm \ref{alg:LUBupdate} iteratively on the points of $N$. 
\begin{itemize}
    \item[(a)] Then it holds $U_{a}(N) \subseteq U' - \R^m_+$.
    \item[(b)] Let $S \subseteq \R^m$ be a set, let $U' \subseteq S + \R^m_+$, and let $N \subseteq S + \R^m_+$. Then it holds $U_a(N) \subseteq S + \R^m_+$.
    \item[(c)] Let $U' \subseteq L' + \R^m_+$ and let $N \subseteq L' + \R^m_+$. Then it holds $U_a(N) \subseteq  \Zb$.
\end{itemize}
\end{proposition}

\begin{proof}
We show claim (a) by induction. We start with $U_a(\emptyset) = U' \subseteq U' - \R^m_+$.
Next, we assume that for some $D \subseteq N$ it holds $U_a(D) \subseteq U' - \R^m_+$. Let $\bar{z} \in N \setminus D$. By Proposition \ref{prop:generalized_local_upper_bound_set_upper_bound_set} it follows that $U_a(D \cup \{ \bar{z} \}) \subseteq U_a(D) - \R^m_+ \subseteq U' - \R^m_+$. By induction, we obtain $U_a(N) \subseteq U' - \R^m_+$.

We also prove claim (b) by induction. We start with $U_{a}(\emptyset) = U' \subseteq S + \R^m_+$. We assume that for some $D \subseteq N$ we have $U_{a}(D) \subseteq S + \R^m_+$. Let $\bar z \in N \setminus D$ and let $\bar{u} \in U_{a}(D \cup \{ \bar z \})$. This means $\bar{u} \in U_a(D) \setminus A$ or $\bar{u} \in P_i$ for some $i \in \{1,\dots,m\}$. In the first case, we have 
$\bar{u} \in U_{a}(D) \setminus A \subseteq U_{a}(D) \subseteq S + \R^m_+$.
In the second case, as $\bar{u} \in P_i \subseteq R_i$, there exists a $u \in A$ such that $\bar{u} = (\bar{z}_i,u_{-i})$. As $u \in A$, we have $\bar z < u$ and we get $\bar z \leq  (\bar{z}_i,u_{-i}) = \bar{u}$. Because 
$\bar z \in N \subseteq S + \R^m_+$, it follows that
$\bar{u} \in \{ \bar z \} + \R^m_+ \subseteq N + \R^m_ + \subseteq S + \R^m_+$. \notag 
Hence, we get $U_{a}(D \cup \{ \bar z \}) \subseteq S + \R^m_+$.
By induction, we obtain $U_{a}(N) \subseteq S + \R^m_+$.

Finally, we show claim (c). We get from assertion (a) that $U_a(N) \subseteq U' - \R^m_+$ and from assertion (b) with $S := L'$ that $U_a(N) \subseteq L' + \R^m_+$. This implies 
$U_a(N) \subseteq (L' + \R^m_+) \cap (U' - \R^m_+) = E(L',U') = \Zb$. 
\end{proof}

Furthermore, iteratively computed local lower bound sets lie in the complement of the interior of the upper image of a set, provided that their inducing point set and the lower bound set of the initial enclosure are contained in the latter set. This is important, for example, for the triangular-inequality-like relation in \cite[Proposition 3.27]{EichfelderHoff2026a} for estimating the width of an enclosure as a quality measure in multiobjective approximation algorithms. 

\begin{proposition} \label{prop:specific_generalized_local_lower_bound_set_in_complement_of_interior_of_upper_image}
Let $S \subseteq \R^m$ be a set, let $\Zb \subseteq \R^m$ be an initial enclosure as in Assumption \ref{assump:initial_enclosure} with $L' \subseteq (S + \inner(\R^m_+))^\complement$, let $M \subseteq (S + \inner(\R^m_+))^\complement$ be a finite set, and let $L_{a}(M) \subseteq \R^m$ be a local lower bound set given $M$ w.r.t.\ $\Zb$ obtained by initializing $L_{a}(\emptyset)  = L'$ and applying Algorithm \ref{alg:LLBupdate} iteratively on the points of $M$. Then it holds $L_{a}(M) \subseteq (S + \inner(\R^m_+))^\complement$. 
\end{proposition}

\begin{proof}
We prove the statement by induction. We start with $L_{a}(\emptyset) = L' \subseteq (S + \inner(\R^m_+))^\complement$. We assume that for some $D \subseteq M$ it holds $L_{a}(D) \subseteq (S + \inner(\R^m_+))^\complement$.
Let $\bar{z} \in M \setminus D$.
Let $\bar{l} \in L_{a}(D \cup \{ \bar{z} \})$. This means that $\bar{l} \in L_a(D) \setminus A$ or there exists some $i \in \{1,\dots,m\}$ such that $\bar{l} \in P_i$. In the first case, we have 
\begin{align}
    \bar{l} \in L_a(D) \setminus A \subseteq L_a(D) \subseteq (S + \inner(\R^m_+))^\complement. \notag 
\end{align}
In the second case, as $\bar{l} \in P_i \subseteq R_i$, there exists some $l \in A$ such that $\bar{l} = (\bar{z}_i,l_{-i})$. 
As $l \in A$, we have $\bar{z} > l$ and we get $\bar z \geq  (\bar{z}_i,l_{-i}) = \bar{l}$. 
We assume that $\bar{l} \in S + \inner(\R^m_+)$.  It follows that $\bar{z} \in \{ \bar{l} \} + \R^m_+ \subseteq S + \inner(\R^m_+)$.
 However, this contradicts $\bar{z} \in M \subseteq (S + \inner(\R^m_+))^\complement$.
Hence, we get $L_{a}(D \cup \{ \bar{z} \}) \subseteq (S + \inner(\R^m_+))^\complement$.
By induction, we obtain $L_{a}(M) \subseteq (S + \inner(\R^m_+))^\complement$.
\end{proof}

When iteratively determining a nonempty, finite local upper bound set by Algorithm \ref{alg:LUBupdate} (see Theorem \ref{thm:generalized_LUB_algorithm_correct}), we have not yet examined whether the order of adding the points in Algorithm \ref{alg:LUBupdate} could lead to different local upper bound sets. We will show in Theorem \ref{thm:uniqueness_of_specific_generalized_local_upper_bound_sets} that the local upper bound sets $U_a(N)$ computed iteratively by Algorithm \ref{alg:LUBupdate} for a finite point set $N \subseteq \R^m$ and an initial enclosure $\Zb \subseteq \R^m$ as in Assumption \ref{assump:initial_enclosure} are unique and do not depend on the order in which the points are applied using Algorithm \ref{alg:LUBupdate}. This property is, for example, implicitly used in \cite{EichfelderWarnow2023}, where it is assumed that the order in which the subproblems are solved to update the local lower and upper bound sets in the respective algorithm does not matter. We emphasize that Theorem \ref{thm:uniqueness_of_specific_generalized_local_upper_bound_sets} does not follow directly from Corollary \ref{cor:unique_generalized_local_upper_bound_set_enclosure}, as we do not assume $N \subseteq \inner(\Zb)$, $\Zb = \cl(\inner(\Zb))$ and $U_a(N) \subseteq \Zb$. To apply Corollary \ref{cor:unique_generalized_local_upper_bound_set_enclosure}, we need to modify the initial enclosure and the point set to satisfy these assumptions without losing the fact that a local upper bound set is computed.

First, because Algorithm \ref{alg:LUBupdate} does not depend on the lower bound set $L'$ of an initial enclosure $\Zb$ as in Assumption \ref{assump:initial_enclosure}, iteratively computed local upper bound sets given by a finite point set and by the initial enclosure are only defined by the upper bound set $U'$ and independent of the lower bound set $L'$. 

\begin{lemma} \label{lem:specific_generalized_local_upper_bound_set_on_another_enclosure}
Let $\Zb \subseteq \R^m$ be an initial enclosure as in Assumption \ref{assump:initial_enclosure}, let $N \subseteq \R^m$ be a finite set, and let $U_{a}(N) \subseteq \R^m$ be a nonempty, finite local upper bound set given $N$ w.r.t.\ $\Zb$ obtained by initializing $U_{a}(\emptyset)  = U'$ and applying Algorithm \ref{alg:LUBupdate} iteratively on the points of $N$ in some order. Moreover, let $\hat{L}' \subseteq \R^m$ be a nonempty, finite and stable set with $\inner(E(\hat{L}',U')) \neq \emptyset$, and let $U'_a(N)$ be the nonempty, finite local upper bound set given $N$ w.r.t.\ $E(\hat{L}',U')$ obtained by initializing $U'_{a}(\emptyset)  = U'$ and applying Algorithm \ref{alg:LUBupdate} iteratively on the points of $N$ in the same order. Then it holds $U_a(N) = U'_a(N)$.
\end{lemma}

The following lemma allows us to assume that all points used for the updates with Algorithm \ref{alg:LUBupdate} are contained in the set $U' - \inner(\R^m_+)$.

\begin{lemma} \label{lem:update_point_position_GLUB}
Let $\Zb \subseteq \R^m$ be an initial enclosure as in Assumption \ref{assump:initial_enclosure}, let $N \subseteq \R^m$ be a finite set, set $\widetilde{N} := N \cap (U' - \inner(\R^m_+))$, let $U_{a}(N) \subseteq \R^m$ be a local upper bound set given $N$ w.r.t.\ $\Zb$ obtained by initializing $U_{a}(\emptyset) = U'$ and applying Algorithm \ref{alg:LUBupdate} iteratively on the points of $N$ in some order, and let $U'_{a}(\widetilde{N}) \subseteq \R^m$ be a local upper bound set given $\widetilde{N}$ w.r.t.\ $\Zb$ obtained by initializing $U'_{a}(\emptyset) = U'$ and applying Algorithm \ref{alg:LUBupdate} iteratively on the points of $\widetilde{N}$ in the same order while skipping the points in $N \setminus \widetilde{N}$. Then it holds $U_{a}(N) = U_{a}'(\widetilde{N})$. 
\end{lemma}

\begin{proof}
We fix an arbitrary ordering $z^1, \dots, z^{|N|}$ of the points in $N$ and prove the assertion by induction on the number $k$ of processed points. At the beginning, we have $U_{a}(\emptyset) = U' = U'_{a}(\emptyset)$.
Now, let $0 \leq k < |N|$, set $D := \{ z^1, \dots, z^k\}$, and let $\bar{z} := z^{k+1}$. 
Assume that $U_{a}(D) = U'_{a}(D \cap \widetilde{N})$ where the points in $D \cap \widetilde{N}$ are processed in the order induced by the chosen ordering of $N$. 
If $\bar{z} \in \widetilde{N}$, then Algorithm \ref{alg:LUBupdate} is applied with the same input $U_a(D) = U'_a(D \cap \widetilde{N})$ and $\bar{z}$, hence $U_{a}(D \cup \{\bar{z}\}) = U'_{a}((D \cap \widetilde{N}) \cup \{ \bar{z} \}) = U'_{a}((D \cup \{ \bar{z} \} ) \cap \widetilde{N})$ .
Otherwise, let $\bar{z} \in N \setminus \widetilde{N}$. Because we skip the point $\bar{z}$ for computing the set $U'_{a}((D \cup \{ \bar{z} \} ) \cap \widetilde{N})$, we have $U_{a}'(D \cap \widetilde{N}) = U'_{a}((D \cup \{ \bar{z} \} ) \cap \widetilde{N})$.
Set $A := \set{u \in U_{a}(D)}{\bar{z} < u}$. 
If $A = \emptyset$, we obtain $U_{a}(D \cup \{\bar{z}\}) = U_{a}(D) = U_{a}'(D \cap \widetilde{N}) = U_{a}'((D \cup \{\bar{z}\}) \cap \widetilde{N})$.
Otherwise, let $A \neq \emptyset$. Then, there exists some $\bar{u} \in U_{a}(D)$ with $\bar{z} < \bar{u}$. By Proposition \ref{prop:generalized_local_upper_bound_set_upper_bound_initial} we have $U_{a}(D) \subseteq U' - \R^m_+$. This implies
$\bar{z} \in \{ \bar{u} \} - \inner(\R^m_+) \subseteq U' - \inner(\R^m_+)$, a contradiction to $\bar{z} \in N \setminus \widetilde{N}$. By induction, we obtain $U_{a}(N) = U_{a}'(\widetilde{N})$.
\end{proof}

We verify that for  a finite point set $N \subseteq \R^m$ and for an initial enclosure $\Zb \subseteq \R^m$ as in Assumption \ref{assump:initial_enclosure} there is only one nonempty, finite iteratively computed local upper bound set. 

\begin{theorem} \label{thm:uniqueness_of_specific_generalized_local_upper_bound_sets}
Let $\Zb \subseteq \R^m$ be an initial enclosure as in Assumption \ref{assump:initial_enclosure}, let $N \subseteq \R^m$ be a finite set, and let $U_{a}(N), U'_{a}(N) \subseteq \R^m$ be two local upper bound sets given $N$ w.r.t.\ $\Zb$ obtained by initializing $U_{a}(\emptyset) = U'_{a}(\emptyset) = U'$ and applying Algorithm \ref{alg:LUBupdate} iteratively on the points of $N$, each in any order. Then it holds $U_{a}(N) = U'_{a}(N)$. 
\end{theorem}

\begin{proof} 
By Lemma \ref{lem:update_point_position_GLUB} both sets $U_a(N)$ and $U'_a(N)$ can be obtained by applying Algorithm \ref{alg:LUBupdate} to the points of the set $\widetilde{N} := N \cap (U' - \inner(\R^m_+))$ in the respective induced orders. We thus assume w.l.o.g.\ $\widetilde{N} = N$. Because the sets $L'$ and $U'$ are nonempty and finite and the set $N$ is finite, we find a point $\tilde{z} \in \R^m$ such that for the finite and stable set $\hat{L}' := \{ \tilde{z} \}$ we have
\begin{align}
    N, L', U' \subseteq \hat{L}' + \inner(\R^m_+). \notag 
\end{align}
We set $\widetilde{\Zb} := E(\hat{L}',U')$. 
As $U'$ is nonempty and $\hat{L}' = \{ \tilde{z} \}$, from $U' \subseteq \hat{L}' + \inner(\R^m_+)$ we derive $\hat{L}' \subseteq U' - \inner(\R^m_+)$. As for any $u \in U'$ we have $0.5(\tilde{z} + u) \in \inner(\widetilde{\Zb})$, it holds $ \inner(\widetilde{\Zb}) \neq \emptyset$. 
Moreover, we have 
\begin{align}
    N \subseteq (\hat{L}' + \inner(\R^m_+)) \cap (U' - \inner(\R^m_+)) = \inner(\widetilde{\Zb}). \notag 
\end{align}
As the set $\widetilde{\Zb}$ satisfies Assumption \ref{assump:initial_enclosure}, due to Lemma \ref{lem:specific_generalized_local_upper_bound_set_on_another_enclosure}, $U_{a}(N), U'_{a}(N) \subseteq \R^m$ are two nonempty, finite local upper bound sets given $N$ w.r.t.\ $\widetilde{\Zb}$. 
Because we have $N, U' \subseteq \hat{L}' + \inner(\R^m_+) \subseteq \hat{L}' + \R^m_+$, by Proposition \ref{prop:generalized_local_upper_bound_set_upper_bound_initial} we obtain $U_{a}(N), U'_{a}(N) \subseteq \widetilde{\Zb}$. 
Since $U'$ is nonempty and finite, $\hat{L}' = \{ \tilde{z} \}$ and $U' \subseteq \hat{L}' + \inner(\R^m_+)$, we have $\inner([l,u]) \neq \emptyset$ for all $l \in \hat{L}'$ and for all $u \in U'$ with $l \leq u$. According to
Proposition~\ref{prop:closure_and_interior_of_enclosure}, we get $\widetilde{\Zb} = \cl(\inner(\widetilde{\Zb}))$.
By Corollary \ref{cor:unique_generalized_local_upper_bound_set_enclosure}, we get $U_{a}(N) = U'_{a}(N)$.
\end{proof}

\section{Conclusions} \label{sec:conclusions}

This paper provides a collection of theoretical properties of local lower and upper bound sets to support the development of image-space-based approximation algorithms in multiobjective optimization. 
Since many enclosure algorithms iterate over the local lower and upper bound sets, we investigated under which conditions these sets are finite. To obtain uniquely defined algorithms, we were also concerned with their uniqueness. Moreover, we have presented properties that are important for convergence proofs of multiobjective approximation algorithms. 

We saw that we can define the concept of local lower and upper bound sets for arbitrary initial sets $\Zb$ with $\inner(\Zb) \neq \emptyset$ and for arbitrary point sets $N \subseteq \R^m$ and provided conditions for their existence. Different initial sets $\Zb$ allow the application of starting heuristics, multi-step approaches, or warm-start techniques in multiobjective optimization algorithms. 
The update algorithms can process points on the boundary of the initial enclosure or outside it. They also allow us to use update sets that are not stable. 
However, local lower and upper bound sets given by an arbitrary initial set $\Zb$ with $\inner(\Zb) \neq \emptyset$ need not be finite, closed, or unique and therefore have limited applicability for approximation algorithms. 
Let $\Zb$ be an initial enclosure satisfying Assumption \ref{assump:initial_enclosure}. If $\Zb = \cl(\inner(\Zb))$ and $M, N \subseteq \inner(\Zb)$ are finite, then the local lower and upper bound sets $L(M)$ and $U(N)$ are unique within the class of local bound sets contained in $\Zb$. They are nonempty and finite. Existence and closedness of local bound sets are, for instance, explicitly assumed in the recent work \cite[Assumption 2.16]{Warnow2026} on quality measures for approximations of the nondominated set. For arbitrary finite sets $M, N \subseteq \R^m$, Algorithms \ref{alg:LUBupdate} and \ref{alg:LLBupdate} initialized with $U'$ and $L'$, respectively, produce nonempty finite sets $U_a(N) \subseteq \R^m$ and $L_a(M) \subseteq \R^m$. For each algorithm, the result is independent of the order in which the update points are processed. 

Our results are particularly well-suited for the development of methods using local lower and upper bound sets in the field of nonconvex and hierarchical multiobjective optimization. It remains an open question which other pre-calculated initial sets, apart from initial enclosures, provide under reasonable assumptions nonempty, unique, closed, local lower and upper bound sets that can be determined in a finite number of steps through iterative updates and even better capture the geometry of optimal sets and are thus appropriate for uniquely defined image-space approximation algorithms. Our definitions allow unbounded sets of local bounds. It remains open how to extend the framework to individual bounds with components in the extended real line $\bar{\R} := \R \cup \{ - \infty, + \infty\}$ and how to use such bounds in approximation algorithms for unbounded multiobjective optimization.

%

\addcontentsline{toc}{section}{References}
\bibliographystyle{plainnat}
\bibliography{literature.bib}

\end{document}